\documentclass[11pt,leqno]{amsart}
\usepackage[letterpaper,textwidth=6.25in,textheight=9in]{geometry}
\usepackage[T1]{fontenc}
\usepackage{lmodern,microtype,amssymb,mathtools}
\usepackage{xcolor}
\definecolor{tocblue}{RGB}{29,70,126}
\usepackage[colorlinks=true,allcolors=black,linktoc=all,
  bookmarksnumbered=true,bookmarksdepth=2]{hyperref}
\makeatletter
\def\l@section{\@tocline{1}{3pt}{1pc}{}{\small\bfseries}}
\makeatother
\hypersetup{pdftitle={The open set condition for planar spectral self-affine measures},
  pdfauthor={Jinjun Li}}
\newtheorem{theorem}{Theorem}[section]
\newtheorem{lemma}[theorem]{Lemma}
\newtheorem{proposition}[theorem]{Proposition}
\numberwithin{equation}{section}

\newcommand{\R}{\mathbb R}
\newcommand{\Q}{\mathbb Q}
\newcommand{\Z}{\mathbb Z}
\newcommand{\N}{\mathbb N}
\newcommand{\C}{\mathbb C}
\newcommand{\ee}{\mathrm e}
\newcommand{\ip}[2]{\langle #1,#2\rangle}
\newcommand{\Span}{\operatorname{span}}
\newcommand{\one}{\mathbf 1}
\newcommand{\E}{\mathbb E}
\newcommand{\Prob}{\mathbb P}
\newcommand{\wh}{\widehat}
\begin{document}
\title[The open set condition for planar spectral self-affine measures]{
  The open set condition for planar\\
  spectral self-affine measures}
\author{Jinjun Li}
\address{School of Mathematics and Information Science, Guangzhou University, Guangzhou, P.~R.~China}
\email{lijinjun@gzhu.edu.cn}

\author{Zhiyi Wu}
\address{School of Mathematics and Information Science, Guangzhou University,
Guangzhou 510006, P.~R.~China}
\email{zhiyi\_wu2021@163.com}
\date{}

\begin{abstract}
We resolve the planar case of the Deng--Chen conjecture.
Let $A$ be a real expanding $2\times2$ matrix and let
$D\subseteq\R^2$ consist of $m\ge2$ distinct digits. If the
self-affine measure generated by $x\mapsto A^{-1}(x+d)$,
$d\in D$, with positive weights is spectral, then the associated
iterated function system satisfies the open set condition.
For the normalized differences of words of equal length we find
a nonzero linear functional taking integer values on every such
difference. Those in its kernel belong to a single cyclic group.
If one eigenvalue is an integer and the other is a rational
noninteger, the integer coordinate alone distinguishes all
words of each fixed length.
\end{abstract}
\maketitle

\begingroup
\hypersetup{linkcolor=tocblue}
\tableofcontents
\endgroup

\section{Introduction}

An orthonormal basis of complex exponentials relates the Fourier
analysis of a measure to the geometry of its support.
Jorgensen and Pedersen~\cite{JP} showed that the Cantor measure
with contraction ratio $1/4$ can be spectral, whereas the usual
middle-third Cantor measure is not. This distinction raises a
structural question. What restrictions does spectrality impose
on the contractions, digits and weights of an iterated function
system?

The question studied here originates in the conjecture of
\L aba and Wang~\cite[Conjecture~3.1]{LW} for homogeneous
self-similar measures on the line. They proposed that spectrality
forces equal weights and arithmetic restrictions on the
contraction and the digits. The Deng--Chen conjecture develops
this question for general self-affine systems by asking whether
spectrality forces equal weights and the open set condition.
We address the planar case without arithmetic assumptions on the
expansion matrix or the digits.

Let $A\in M_2(\R)$ have all eigenvalues of modulus greater than one,
and let $D\subseteq\R^2$ consist of $m\ge2$ distinct digits. For
$p_d>0$ with $\sum_{d\in D}p_d=1$, let $\mu$ be the unique
probability measure satisfying
\begin{equation}\label{invariant}
 \mu=\sum_{d\in D}p_d(\phi_d)_*\mu,
 \qquad \phi_d(x)=A^{-1}(x+d).
\end{equation}
The measure is \emph{spectral} if there is a countable set
$\Lambda\subseteq\R^2$ such that
$\{\ee(\ip{\lambda}{x}):\lambda\in\Lambda\}$ is an orthonormal
basis of $L^2(\mu)$, where $\ee(t)=\exp(2\pi\mathrm i t)$.
Such a set $\Lambda$ is called a \emph{spectrum} of $\mu$.
The iterated function system satisfies the \emph{open set condition}
(OSC) if some nonempty open set $O\subseteq\R^2$ satisfies
\[
 \bigcup_{d\in D}\phi_d(O)\subseteq O,
 \qquad \phi_d(O)\cap\phi_{d'}(O)=\varnothing
                         \quad(d\ne d').
\]

Dutkay and Lai~\cite{DL} proved that a self-affine measure
with no overlap can admit a frame measure only if the weights
are equal. Deng and Chen~\cite{DC} established equal weights
and a weak form of measure non-overlap for every spectral
self-affine measure. They also proved the open set condition for
integral data. This leaves the separation assertion of their
Conjecture~2 for general real data. We prove it in the plane.

\begin{theorem}\label{fullplane}
Let $A\in M_2(\R)$ be expanding, let $D\subseteq\R^2$ consist of
$m\ge2$ distinct digits, and let the weights in \eqref{invariant}
be positive. If $\mu$ is spectral, then $p_d=1/m$ for every $d\in D$,
and the associated iterated function system satisfies the OSC.
\end{theorem}

The one-dimensional case is known from~\cite[Theorem~1.1]{LiLine}.
For a self-similar measure $\nu$ on the line with expansion $a$
and digit set $E$, a single nonzero frequency $\lambda$ with
$a^{-s}\lambda(E-E)\subseteq\Z$ for $s=1,2$ forces $a$ to be
rational and the digit differences to be commensurate, that is,
contained in a cyclic subgroup of $\R$. In the plane an analogous
frequency gives information only on a projection. Two words may
then have the same projected translation.

Our proof controls the differences missed by the projection.
Let $\Delta$ denote the set of normalized word differences
\[
 \Delta=\bigcup_{n\ge1}
 \left\{\sum_{i=0}^{n-1} A^i u_i : u_i\in D-D\right\}.
\]
We will show that, under the hypotheses of Theorem~\ref{fullplane},
there are a nonzero real linear functional $f$ and $0\ne v\in\ker f$
such that
\begin{equation}\label{twostages}
       f(\Delta)\subseteq\Z,\qquad
             \Delta\cap\ker f\subseteq\Z v .
\end{equation}
Thus every nonzero member of $\Delta$ has norm at least
$\min\{1/\|f\|,\|v\|\}$. Almost sure decoding will exclude
zero differences between distinct words of the same length.

For the equal-weight measure, An, Liu and Wei~\cite[Theorems~1.1
and~1.4]{ALW} show that in any dimension a spectrum containing
zero induces a weighted Fourier Parseval frame
at each finite level. On the line, they use these frames to give
an independent proof of integrality and commensurability when
$a>1$ and the zeros of $t\mapsto\sum_{d\in E}\ee(td)$ lie in a
finite union of lattices. Under these hypotheses they also prove
that all spectra of $\nu$ containing zero lie in a common lattice.

When exactly one of two rational eigenvalues is integral,
the integer coordinate in diagonal coordinates already
distinguishes all words of each fixed length
(Theorem~\ref{finalmixed}).

Theorem~\ref{fullplane} also covers planar self-similar
systems with a common linear part,
\[
 \psi_j(x)=rUx+t_j,\qquad 0<r<1,\quad U^TU=I_2,
 \quad 1\le j\le m,
\]
where $U$ is fixed and the translations $t_j\in\R^2$ are distinct.
Indeed, take $A=r^{-1}U^T$ and $D=\{At_1,\ldots,At_m\}$.
Finite-order orthogonal parts reduce to scalar expansions by
blocking. For rotations of infinite order, Theorem~\ref{matrixalmost}
applies directly.

There is also an extensive constructive theory. \L aba and
Wang~\cite{LW} proved that compatible pairs with integer data
generate spectral self-similar measures on the line. In arbitrary
dimension, Dutkay, Haussermann and Lai~\cite{DHL} proved that
Hadamard triples with an expanding integer matrix and integer
digits generate spectral self-affine measures. These results
establish spectrality from prescribed arithmetic data. Theorem~\ref{fullplane}
obtains geometric separation from spectrality for real planar data.

\smallskip\noindent\textbf{Proof strategy.}\enspace
Almost sure decoding identifies $L^2(\mu)$ with the product space
of digit sequences. Following~\cite[Section~2.3]{LiLine}, we test a centered
coordinate at a distant site $j$. Parseval gives a probability
law on the spectrum. Every frequency of positive mass has
exactly one digit factor orthogonal to the constant, at site $j$.
We compare its zeros against fixed frequencies, called anchors,
at $j$ and at fixed earlier sites.

Section~\ref{sec:prelim} shows how these comparisons constrain
the earlier factors. A finite limiting set of anchors at $j$
forces those factors to be constant. If the set lies on a line,
the factors are constant on the corresponding rows of digits.
We first use this observation to prove that a scalar
expansion must be integral.

For scalar expansions the possible lines depend on the sampled
frequency. In Section~\ref{sec:algline} we show that a line
with incommensurate projected digits cannot support the
functions of a digit partition required by the moving test.
Conditional orthogonality lets us multiply each exponential
by a mean-zero function at a later site. The new vectors lie in
the orthogonal complement of the span of the line, yet their
coefficients control the original high-frequency coefficients.

Section~\ref{sec:nonscalar} treats the nonscalar matrices apart
from the mixed rational case. For integral expansions in triangular
coordinates, we first obtain a discrete projection and then
control the differences in its kernel by applying the same test
to blocks. For rational matrices without algebraic-integer
eigenvalues we exploit a two-dimensional fact. For such a matrix
$S$, integrality of both $v\ne0$ and $S^nv$ forces an exponential
lower bound for $\|v\|$ in terms of $n$.
This controls both the decay of mask products and the number of
congruences that a pair of frequencies can satisfy.

Section~\ref{sec:mixed} considers an integer eigenvalue and a
rational noninteger eigenvalue. We prove that the integer
coordinate distinguishes all words of each fixed length.
The key point is that a bounded number of exceptional sites
can be avoided by one of a fixed number of residue classes.
The needed decay holds on each of these classes.

\section{Spectral completeness and scalar expansions}\label{sec:prelim}

\subsection{Decoding and reduction to full affine span}\label{sec:prelim-reduction}
We give a direct proof of the uniformity and decoding properties
used below, following the uniformity result of Deng and Chen~\cite{DC}.
Write $\N=\{1,2,\ldots\}$ and let
$\Pi(\omega)=\sum_{s\ge1}A^{-s}\omega_s$ on $D^{\N}$ with
product weights $(p_d)$. For a word $I=(d_1,\ldots,d_n)\in D^n$
let $\phi_I=\phi_{d_1}\circ\cdots\circ\phi_{d_n}$ and put
$\mu_I=(\phi_I)_*\mu$, $h_I=d\mu_I/d\mu$ and $w_I=h_I\circ\phi_I$.
Iteration of \eqref{invariant} bounds $h_I$ by the reciprocal of
the word probability. Also $w_I>0$ almost everywhere for $\mu$.
For bounded $f$ the density of $(\phi_I)_*(f\mu)$ with respect to
$\mu$ is $(f\circ\phi_I^{-1})h_I$. Parseval gives
\[
 \int |f|^2w_I\,d\mu
 =\sum_{\lambda\in\Lambda}
     \left|\int f(x)\ee(-\ip{\lambda}{\phi_I(x)})\,d\mu(x)\right|^2 .
\]
Translations affect only the phases, so $w_I=w_n$ depends only
on $n$. Since $h_{dI}=h_d(h_I\circ\phi_d^{-1})$, we have
$w_{n+1}=(w_1\circ\phi_I)w_n$ almost everywhere. For the left
shift $\sigma$ it follows that
\[
            w_1\circ\Pi=(w_{n+1}/w_n)\circ\Pi\circ\sigma^n
            \qquad\text{almost surely}.
\]
Thus $w_1\circ\Pi$ is independent of every finite prefix and
hence is constant almost surely. As $\Pi$ has law $\mu$,
$w_1=c>0$ almost everywhere.

Write $\one_E$ for the indicator of a set $E$. It follows that
$h_d=c$ almost everywhere for $\mu_d$, hence almost everywhere
for $\mu$ on $E_d=\{h_d>0\}$, where the two measures are equivalent.
Thus $h_d=c\one_{E_d}$ up to null sets and
$\sum_d p_d\one_{E_d}=1/c$ almost everywhere.
Order the translated supports $\phi_d(\operatorname{supp}\mu)$
by decreasing maxima of a linear functional separating the
translations $A^{-1}d$. For the first digit $d$, the region above all other
maxima has positive $\mu_d$-mass, and hence positive $\mu$-mass
in $E_d$. Thus $p_d=1/c$, and the identity forces $E_d$ to be
disjoint modulo null sets from every other $E_{d'}$. Repeating
in order, ignoring the sets already separated, gives $p_d=1/m$
for every $d$.
The sets $E_d$ recover the first digit almost surely. Once $d$ is known, $\phi_d^{-1}$ recovers the coded tail.
Repeating at every site recovers the entire sequence almost surely.
Pullback by $\Pi$ is therefore unitary onto $L^2(D^{\N})$.
In particular, distinct words of the same length give different
maps, since identical maps on a common random tail would violate
decoding.

Conjugate by $x\mapsto x-(A-I)^{-1}d_0$ to send a digit $d_0$ to
zero. The normalized translations
$A^n\phi_I(0)=\sum_{s=1}^n A^{n-s}d_s$ form the nested sets
$D_n=D+AD+\cdots+A^{n-1}D$. With $\#D_n=m^n$ by decoding,
the criterion of He and Lau~\cite[Theorem~4.4]{HeLau} makes
the OSC equivalent to
\begin{equation}\label{sep}
 \inf_{n\ge1,\ (u_0,\dots,u_{n-1})\in(D-D)^n\setminus\{0\}}
                      \left\|\sum_{i=0}^{n-1}A^i u_i\right\|>0 .
\end{equation}
Indeed, padding with the zero digit identifies this bound with
uniform discreteness of $\bigcup_nD_n$ and absence of exact
overlaps. The same padding shows that a separation bound for
the block system $(A^q,D_q)$ suffices for the original one.
The block digits are distinct and have equal weights.

It suffices to prove the theorem when $D-D$ spans $\R^2$.
Indeed, let
$H_*=\Span_{\R}\{A^tu:u\in D-D,\ t\in\Z\}$.
If $\dim H_*=1$, restriction to this invariant line preserves
spectrality, since the projected frequencies give the same
orthonormal basis on the support. Lemma~\ref{scalaraux} below
with a one-dimensional auxiliary space gives an integer expansion
and commensurate digit differences. In the absence of exact
overlaps this gives \eqref{sep}.
If $\dim H_*=2$ but $D-D$ spans a line, then $D+AD$ has full
affine span. Replace $(A,D)$ by $(A^2,D+AD)$ and use the preceding
blocking argument. Henceforth in the plane we assume that
$D-D$ spans $\R^2$.

Translate the spectrum so that $0\in\Lambda$. Put
$K=L^2(D,m^{-1}\#)$, where $\#$ is counting measure, and
$\mathcal H=L^2(D^{\N})$ with uniform product probability.
We write $1$ for the constant function with value one, $\C1$
for the constants and $1^\perp$ for the mean-zero functions.
Inner products are linear in the first entry. For $\lambda,t\in\R^2$ set
\[
 x_s(\lambda)(d)=\ee(\ip{\lambda}{A^{-s}d}),\qquad
 x_\lambda=\bigotimes_{s\ge1}x_s(\lambda),\qquad
 M_D(t)=m^{-1}\sum_{d\in D}\ee(\ip{t}{d}).
\]
As $x_\lambda(\omega)=\ee(\ip{\lambda}{\Pi(\omega)})$,
$(x_\lambda)_{\lambda\in\Lambda}$ is an orthonormal basis of
$\mathcal H$. With $\wh\mu(t)=\int\ee(-\ip{t}{x})\,d\mu(x)$,
independence gives
\[
 \ip{x_\lambda}{x_\gamma}
 =\wh\mu(\gamma-\lambda)
 =\prod_{s\ge1}M_D\big((A^{-s})^T(\lambda-\gamma)\big).
\]
For fixed $\lambda,\gamma$ the deviations from one are absolutely
summable, so a zero product requires a zero factor. We say that
$\lambda$ has a \emph{zero against} $\gamma$ at $s$ if
$x_s(\lambda)\perp x_s(\gamma)$. For $A=aI_2$ we have
$x_s(\lambda)(d)=\ee(a^{-s}\ip{\lambda}{d})$, and on the line
$x_s(\tau)(d)=\ee(a^{-s}\tau d)$.

For $J\subseteq\N$ put $J^c=\N\setminus J$ and
$\mathcal H_J=L^2(D^J)$ with uniform product probability.
We identify $\mathcal H$ with $\mathcal H_J\otimes\mathcal H_{J^c}$,
with $\mathcal H_\varnothing=\C$ and empty tensor $1$.
For finite $J$ write $x_\lambda^{\widehat J}=\bigotimes_{s\notin J}
x_s(\lambda)$, using $\widehat s$ for $\widehat{\{s\}}$.
Write $w_\lambda^{[N]}=\bigotimes_{s>N}x_s(\lambda)$ for the tail.

\begin{lemma}\label{tracelemma}
If $J\subseteq\N$ is finite and $g\in\mathcal H_{J^c}$ is a unit vector,
then $\sum_{\lambda\in\Lambda}|\ip{g}{x_\lambda^{\widehat J}}|^2=m^{|J|}$.
For an orthonormal family of unit products this is an upper bound,
also with auxiliary factors on the complementary side.
\end{lemma}
\begin{proof}
Sum Parseval or Bessel over an orthonormal basis on $J$ tensored
with $g$.
\end{proof}

\subsection{Frequency estimates and finite auxiliary factors}\label{sec:patterns}

We shall repeatedly use the following consequence of the unit
equation theorem \cite[Theorem~1.1]{ESS}. When all differences
of arguments belong to a fixed finite-dimensional rational space,
all ratios inside minimal vanishing subsums of at most $m$ unit
phases belong to one finite set. Divide a minimal subsum by minus
its first term. The remaining tuple belongs to a fixed finite-rank
multiplicative group and solves a nondegenerate unit equation.
There are only finitely many lengths to consider.

We recall a good-run estimate from~\cite[proof of Lemma~3.3]{LiLine}. Write
$|a|=P/B$ with $P>B\ge2$ coprime. For $T>1$, set
$z_i=T(B/P)^i$ for $i\ge0$ and
$n=\lfloor\log T/\log(P/B)\rfloor$, the last index with $z_n\ge1$.
For $0<\varepsilon<1/(P+B)$ call a site $i$ good if
$\operatorname{dist}(z_i,\Z)<\varepsilon$ and bad otherwise.
At least $c\log(n+1)-C$ sites in $\{1,\ldots,n\}$ are bad.
Indeed, let $k_i$ be a nearest integer to $z_i$. At consecutive
good sites $Pk_{i+1}=Bk_i$. A good run of length $r$ ending at $i$
therefore gives $B^{r-1}\mid k_i$ and $r\le C_1(n-i+1)$,
as $1\le k_i\le (P/B)^{n-i+1}+1$. Reading backwards,
each run and the preceding bad site multiply one plus the
length already read by at most $C_1+2$. This proves the count.

For scalar expansions in one or two dimensions with $D-D$
spanning the ambient space, choose $u\in D-D$ with
$|\ip{t}{u}|$ comparable to $\|t\|$. Apply the count with
$T=|\ip{t}{u}|$. Each bad site gives a fixed loss in the mask,
so the product formula yields
\begin{equation}\label{decay}
 |\wh\mu(t)|\le C\bigl(\log(2+\|t\|)\bigr)^{-\beta}
 \qquad(\beta>0).
\end{equation}

Keep $|a|=P/B$ with $P>B\ge2$ coprime and assume $D-D$ spans
the ambient space. Consider an orthonormal family
$(y_i\otimes x_{\tau_i})_{i\in I}$ with unit auxiliary vectors
$y_i$ in a Hilbert space $V$. The frequencies $\tau_i$ may repeat.
For a fixed bounded one-site test $h$ put $h_j(\omega)=h(\omega_j)$.
For any translate $F$ of a finitely generated additive subgroup
of the ambient space and any unit vector $g\in V$, we have
\begin{equation}\label{fixedgroupvanish}
 \lim_{j\to\infty}
 \sum_{i:\,\tau_i\in F}
 |\ip{g\otimes h_j}{y_i\otimes x_{\tau_i}}|^2
 \one_{\{M_D(a^{-j}\tau_i)=0\}}=0.
\end{equation}
For distinct indices with nonorthogonal auxiliary factors
there must be a mask zero in the scalar process.

Pass to the group generated by $F$ and the translation vector.
The phases of all pairs from this group at all positions belong
to the exponential image of one finite-dimensional rational vector
space, since $a$ is rational. By the unit equation argument above, all ratios within
minimal vanishing subsums belong to one finite set. Thus, at any
zero position $s$ of a difference $\delta$ there is some $u\in D-D$
with
\[
         \ip{\delta}{u}=a^s(n+\alpha),\qquad n\in\Z ,
\]
where $\alpha$ belongs to a fixed finite subset of $(0,1)$.
Let $\Gamma$ be the additive group generated by $1$, these
representatives and the pairings of the group generators with
$D-D$. It is free abelian of finite rank. Coprimality implies that
$n+\alpha\in B^s\Gamma$. The quotient by
$\Gamma\cap\Q=q^{-1}\Z$ is free abelian of finite rank. No
nonzero member of a fixed finite set in this quotient is divisible
by arbitrarily large powers of $B$. Thus $\alpha$ is rational for
large $s$, and $(n+\alpha)/B^s\in q^{-1}\Z$. Consequently
$q\ip{\delta}{u}$ is a nonzero integer divisible by $P^s$.
Thus $\|\delta\|\ge c_1P^s$ at every zero position, reducing $c_1>0$
for the finitely many small positions by continuity of the mask at zero.

Every frequency contributing to \eqref{fixedgroupvanish} therefore has
norm at least $c_1P^j$. In the shell
$P^{n_k}\le\|\tau_i\|<P^{n_{k+1}}$, $n_k=k^b$ with a large fixed
integer $b$, the products of the auxiliary factor and the first
$N=n_{k+1}+C$ digit factors are orthonormal for a sufficiently
large fixed integer $C$, and $N\ge j$ for every contributing shell.
In fact the lower bound on pair distances just proved bounds
all zero positions by $N$. Also
$\log\|a^{-N}\tau_i\|\ge n_k(\log B)/2$ for large $k$.
By \eqref{decay} the squared constant-tail coefficient is
$O(k^{-b\rho})$ for some $\rho>0$ independent of $k$ and $b$,
by the spanning assumption. Bessel's inequality, applied to $g$
tensored with the prefix of $h_j$, gives the same bound for the
shell mass. Choose
$b\rho>1$ and sum the convergent series starting at an index tending
to infinity. This proves \eqref{fixedgroupvanish}.

A finite prefix will remain when we restrict to a line of frequencies.
We give the version of the one-dimensional argument of~\cite[Sections~2--3]{LiLine}
that allows this auxiliary factor.

\begin{lemma}\label{scalaraux}
Let $D\subseteq\R$ consist of $m\ge2$ distinct digits, and let
$\mathcal H$ be the uniform scalar digit space with expansion $|a|>1$.
Suppose that an orthonormal family $y_i\otimes x_{\tau_i}$, with
unit vectors $y_i$ in a finite-dimensional Hilbert space $V$, has
closed span containing $g\otimes\mathcal H$ for some unit $g\in V$.
Then $a\in\Z$ and $D-D\subseteq c\Z$ for some $c>0$.
\end{lemma}
\begin{proof}
Choose a reference index with $\ip{g}{y_0}\ne0$ and translate
the frequencies so that $\tau_0=0$. Put
$h(d)=(d-\bar d)/\sigma$, where $\bar d$ and $\sigma>0$ are the
digit mean and standard deviation, and let $H_j=h(\omega_j)$.
Let $S_j$ consist of indices whose scalar mask has its only zero
against zero at $j$, and let $P_j$ project onto their family vectors.
The coefficients of $y_0\otimes H_j$ vanish outside $S_j$ by
centering and orthogonality of the other family members to
$y_0\otimes1$.
Pairing with $g\otimes H_j$ in the closed span and applying
Cauchy--Schwarz gives, for $w_j(i)=|\ip{g\otimes H_j}{y_i\otimes x_{\tau_i}}|^2$,
\[
 \sum_{i\in S_j}w_j(i)=\|P_j(g\otimes H_j)\|^2
       \ge\kappa:=|\ip{g}{y_0}|^2>0 .
\]

Fix $k$ with $\tau_k\ne0$. For large $j$, $k\notin S_j$.
For $i\in S_j$ the coefficient of $y_k\otimes H_jx_{\tau_k}$
at $i$ vanishes unless $M_D$ has zeros at both $a^{-j}\tau_i$
and $a^{-j}(\tau_i-\tau_k)$. At either zero $t$, Taylor's formula
gives $|M_D'(t)|\le\frac12\|M_D''\|_\infty |a|^{-j}|\tau_k|$,
and the tested factor has modulus $|M_D'(t)|/(2\pi\sigma)$.
By Lemma~\ref{tracelemma},
\[
 \|P_j(y_k\otimes H_jx_{\tau_k})\|^2
 +\sum_{\substack{i\in S_j\\M_D(a^{-j}(\tau_i-\tau_k))=0}}
       w_j(i)
 \le C|\tau_k|^2|a|^{-2j}.
\]
In the orthonormal expansion of $g\otimes(F-\E F)$ all terms with
$\tau_k=0$ vanish. Finite approximation and the uniform bound
on multiplication by $H_j$ therefore give
\[
 \|P_j(g\otimes H_j(F-\E F))\|\longrightarrow0
                         \qquad(F\in\mathcal H).
\]

Fix $s$. Expand the vectors $g$ tensored with centered tests at
$s$, then contract the remaining sites against constants. Thus
the vectors
\[
 y_k\otimes x_s(\tau_k),\qquad
 \tau_k\ne0,\quad \ip{1}{x_{\tau_k}^{\widehat s}}\ne0,
\]
span a space containing $g\otimes1^\perp$. Choose finitely many
that suffice. For each chosen $k$, replace the $s$th factor of
$x_{\tau_k}$ by $1$ to obtain a fixed $F$ with $\E F\ne0$.
If an index $i\in S_j$ has a zero against $k$ off $\{s,j\}$,
its coefficient in $g\otimes H_j F$ vanishes. The preceding
limit bounds the total $w_j$-mass of these indices by $o(1)$
after division by $|\E F|^2$. The derivative estimate also
excludes a zero at $j$ up to mass $o(1)$. Orthogonality now forces
$y_i\otimes x_s(\tau_i)$ to be orthogonal to all chosen vectors
outside this exceptional mass. Since $w_j(i)>0$ implies
$\ip{g}{y_i}\ne0$, we get $x_s(\tau_i)\in\C1$.

Apply this simultaneously at $s=1,2$. On a set of mass at least
$\kappa-o(1)$,
\[
       a^{-s}\tau_i(D-D)\subseteq\Z\qquad(s=1,2).
\]
Every such $\tau_i$ is nonzero, so $a\in\Q$ and the digit
differences are commensurate. Fix $0\ne u\in D-D$. The first
inclusion puts the same mass in the fixed cyclic group
$(a/u)\Z$. If $a$ were nonintegral, \eqref{fixedgroupvanish},
which allows the auxiliary factors $y_i$, would force this mass
to tend to zero. Hence $a\in\Z$.
\end{proof}

\subsection{Moving zeros and fixed sites}\label{sec:movingspaces}
We establish the part of the moving test common to all expanding
matrices. For $v\ne0$ let
\[
 h(d)=c_v\ip{v}{d-\bar d},\qquad
 \bar d=m^{-1}\sum_{d\in D}d,\qquad \|h\|_2=1,
 \qquad H_j(\omega)=h(\omega_j).
\]
Sample $\lambda\in\Lambda$ with probability
$p_j(\lambda)=|\ip{H_j}{x_\lambda}|^2$. For $B\subseteq\R^2$ put
$p_j(B)=\sum_{\lambda\in\Lambda\cap B}p_j(\lambda)$.
Every frequency of positive mass is nonzero and has $j$ as its
only zero against $0$, by orthogonality and the product formula.
For each anchor $\gamma\in\Lambda$ record the indicator of a zero
against $\gamma$ at $j$ and the indicators of zeros at the fixed
sites $s\ge1$. Also record $z_j=|\ip{h}{x_j(\lambda)}|$.
Pass to any weakly convergent subsequence of these joint laws,
which exist by compactness of the countable product. Write
$Z_\gamma,Z_{\gamma,s},z$ for the limiting variables and set
\[
 S=\{\gamma\in\Lambda:Z_\gamma=1\},\qquad
 U_s=\bigcap_{\gamma\in\Lambda:\,Z_{\gamma,s}=1} x_s(\gamma)^\perp\subseteq K .
\]
We may record additional indicators in the same limit.
By Lemma~\ref{tracelemma}, $p_j\{z_j\le\varepsilon\}\le m\varepsilon^2$,
and the open-set inequality for weak convergence gives
$\Prob\{z<\varepsilon\}\le m\varepsilon^2$. Hence $z>0$ almost surely.
Consequently, almost surely every finite
subset of $S$ occurs as simultaneous anchors at $j$ for arbitrarily
large $j$ with $z_j$ bounded away from zero. This follows by
considering all finite lists and positive rational lower bounds
for $z_j$, using open events $z_j>c$.

We will use the following finite-dimensional observation throughout.
Each $U_s$ is determined by a finite list of the indicated
orthogonality constraints, since their normals span a subspace of
$K$. In particular it takes only countably many values. The event
$U_s\subseteq W$ for a fixed $W$ is a countable union of events
requiring finitely many indicators to be one. Each such event
forces $x_s(\lambda)\in W$ exactly at the finite stages.
Probabilities of finite unions converge. Exhausting the union
therefore transfers any finite list of these inclusions to the
original factors with lower limiting probability at least that
of the limiting event. We may impose any additional finite
indicator conditions at the same time. In particular $U_s\ne0$
almost surely.

\begin{lemma}\label{movingspaces}
Almost surely $0\in S$, and each $\gamma\in\Lambda\setminus S$ has
$Z_{\gamma,s}=1$ at some fixed site. The following conclusions
hold almost surely at every site $s$.
\begin{enumerate}
\item On $\{S\text{ finite}\}$ we have $U_s=\C 1$.
\item On $\{S\subseteq L\}$ for a fixed line $L=\R e$ through zero,
$U_s$ is contained in the space of functions constant on the
rows of equal $\ip{e}{A^{-s}d}$.
\end{enumerate}
More generally, suppose that on an event of positive probability
$S\subseteq F\subseteq\Lambda$ and $U_s=W_s$ for $s\in T$, where
$F,T$ and the spaces $W_s$ are fixed. There exists $g_0\in\mathcal H$
with $\ip{1}{g_0}>0$ such that
\begin{equation}\label{localizedphi}
 Qg_0\in\mathcal K(F):=\overline{\Span}\{x_\gamma:\gamma\in F\}
\end{equation}
for every product $Q$ acting at finitely many sites in $T$ by
linear maps $K\to W_s$ and as the identity elsewhere, including $Q=I$.
\end{lemma}
\begin{proof}
The inclusion $0\in S$ holds by construction. For a fixed $\gamma$,
the sampled frequency differs from $\gamma$ for all sufficiently
large $j$, since a fixed frequency cannot have its sole zero at
arbitrarily large sites. At a zero against $\gamma$ at $s\ne j$,
$|\ip{1}{x_s(\lambda)}|\le C_\gamma\|A^{-s}\|$.
Omitting $s,j$ in Lemma~\ref{tracelemma} bounds the probability
by $m^2 C_\gamma^2\|A^{-s}\|^2$. Since $\lambda\ne\gamma$ requires a zero, the probability
of no zero at $j$ or among the first $M$ sites is bounded by
$m^2 C_\gamma^2\sum_{s>M}\|A^{-s}\|^2$. Pass to the limit
and then let $M\to\infty$, using exponential decay.

To prove \eqref{localizedphi}, let $\mathcal V$ be the span of
all $Q^*x_\gamma$ with $\gamma\in\Lambda\setminus F$ and $Q$ as stated. Fix
$f\in\mathcal V$ and a finite representation of $f$. On the given
event of probability $p>0$ each term has a fixed zero against its
anchor at some $s$. If $Q$ acts there, $x_s(\gamma)\perp W_s$
by the definition of $U_s$. Thus the zero survives the change
of factor. More precisely, the possible lists of these zero sites
give a countable union of indicator events covering our event
up to a null set. Retain a finite subunion of probability $>p/2$,
using only lists satisfying the stated orthogonality at changed
sites. For $j$ beyond all these sites and the supports of the
operators, these indicators force $\ip{H_j f}{x_\lambda}=0$.
By Parseval, for all sufficiently large $j$ along the subsequence,
\[
       \|h\|_\infty^2\|1-f\|^2
       \ge \|H_j(1-f)\|^2>p/2 .
\]
The projection $g_0$ of $1$ onto $\mathcal V^\perp$ is nonzero
and has the required properties by completeness.

For (1), fix a value $S=F$ finite and $U_s=W$ on an event of
positive probability. On the complementary sites choose $q$
with $\ip{1}{q}=1$ and $\ip{x_\gamma^{\widehat s}}{q}=0$
for $\gamma\in F\setminus\{0\}$. Indeed, for each such $\gamma$
choose a distinct large site $t\ne s$ where $x_t(\gamma)$ is
nonconstant. All sufficiently large $t$ work, since the pairings
on $D-D$ tend to zero and cannot all vanish. Use a factor orthogonal
to $x_t(\gamma)$ with mean one there, and constants elsewhere.
Contracting $\mathcal K(F)$ against $q$ leaves only constants at
$s$. Apply this to $Qg_0$ for $Q_s a=\ip{a}{1}u$, $u\in W$.
Since $g_0\in\mathcal K(F)$, the contraction equals
$\ip{g_0}{1}u$. Hence $W=\C1$.

For (2) take $F=\Lambda\cap L$, fix a value $U_s=W$ of positive
probability on this event, and use the same maps with $q=1$.
The contraction of $\mathcal K(F)$ now lies in the row space,
so $W$ is contained in that space. Countability of the possible
finite sets and spaces proves both assertions.
\end{proof}

In particular, if $S$ is finite almost surely, for every fixed $M$
we have along the chosen subsequence
\begin{equation}\label{matrixagreement}
 p_j\{x_s(\lambda)\in\C1\text{ for }1\le s\le M\}\longrightarrow1 .
\end{equation}

We record two facts about a line of anchors. The first also
applies when the projected digits approach one another.

\begin{lemma}\label{smalldet}
Fix distinct real numbers $c_1,\ldots,c_m$. For bounded real
$r_1,\ldots,r_m$ the matrix $[\ee(t c_i r_d)]_{i,d=1}^m$ has
rank equal to the number of distinct $r_d$ for all sufficiently
small $t\ne0$, uniformly for a fixed bound on the $r_d$.
\end{lemma}
\begin{proof}
Keep one column per distinct value and the first $b$ rows, where
$b$ is the number of retained columns. Put $z=2\pi\mathrm i t$.
The determinant of $[\exp(zc_i r_d)]$ divided by the Vandermonde
product in the retained $r_d$ extends holomorphically across
coincidences by alternation. Expanding the exponentials, the
first possible degree is $\binom b2$, from the distinct powers
$0,\ldots,b-1$. Its coefficient is the Vandermonde product in
$c_1,\ldots,c_b$ divided by $\prod_{i=0}^{b-1}i!$, up to sign.
It is nonzero, and the remainder is uniform on bounded sets.
\end{proof}

Suppose next that $A^Te=\alpha e$, $L=\R e$, and $\mathcal R$
is the space of functions constant on rows of equal $\ip{e}{d}$.
For any $m$ fixed distinct anchors $c_i e$, whenever they all
give zeros at a sufficiently large $j$, the phases $x_j(\lambda)$
sum to zero separately on every row. Indeed, use Lemma~\ref{smalldet} with $t=-\alpha^{-j}$
and $r_d=\ip{e}{d}$, grouping equal columns.

\begin{lemma}\label{rowtail}
If on an event of positive probability $S\subseteq L$ and
$U_s=\mathcal R$ for all $s>n_0$, then $\alpha\in\Z$ and the projected
differences $\{\ip{e}{u}:u\in D-D\}$ are commensurate.
\end{lemma}
\begin{proof}
Use \eqref{localizedphi} with $F=\Lambda\cap L$ and $T=\{s>n_0\}$.
Project the first $b$ sites of this tail onto constants. These
projections converge strongly to projection onto the constant
tail, as is seen on cylinder functions. Applied to $g_0$, the
limit is $g\otimes1$ with $g\ne0$. Following the projections
by any fixed finite collection of maps sending constants to row
functions, and taking $b$ beyond their sites, still gives allowed
products in \eqref{localizedphi}. Hence after normalizing $g$,
$
       g\otimes\mathcal H_{\rm row,tail}\subseteq\mathcal K(F),
$
where the tail consists of functions of the row labels.
Test Parseval in $\mathcal K(F)$ on $g$ tensored with a normalized
row indicator at one tail site and constants elsewhere. Each
squared coefficient is the row probability times a quantity
independent of the row, since the corresponding phase is constant
of modulus one on each row. Their sum is one, so all rows have
equal probability. The line frequencies $\gamma=c e$ have scalar
tail frequencies $\alpha^{-n_0}c$ with distinct projected digits
$\ip{e}{d}$, at least two by affine span. Lemma~\ref{scalaraux},
with the prefix as auxiliary space, gives the conclusion.
\end{proof}

\subsection{From row constraints to lattices}

Suppose the phases are constant on the rows at each of several
sites. If at many of these sites they satisfy even one further
linear equation, the frequencies lie in finitely many translates
of lattices. The following lemma will apply to both scalar
expansions and rational diagonal matrices. A rectangular lattice
means a translate of $\tau\Z\times\tau'\Z$ with $\tau\tau'\ne0$.

\begin{lemma}\label{rowexceptions}
Let $A=\operatorname{diag}(a,b)$ be expanding with $a,b\in\Q$ and either
$a=b$ or $|a|\ne|b|$. Partition $D$ by the second coordinate, with row space
$\mathcal R$, and suppose some row contains two letters.
There exists $R_0=R_0(A,D)$ such that, if $x_s(\lambda)$ belongs
to a prescribed proper subspace of $\mathcal R$ at each of
$R_0+1$ fixed sites $s$, then all such $\lambda$ lie in a finite
union of lattice translates. If $|a|\ne|b|$, the lattices can
be taken rectangular.
\end{lemma}
\begin{proof}
The number $r$ of rows is at least two by full affine span.
Choose representatives
$d_1,\ldots,d_r$. Each prescribed subspace gives an equation
\[
       \sum_{i=1}^r c_{s,i}\ee(\ip{\lambda}{A^{-s}d_i})=0
\]
with coefficients not all zero. Retain a parity containing at
least half the chosen sites.
Choose a common positive integer $Q$ so that $p_s=Qa^{-s}$ and
$q_s=Qb^{-s}$ are integral at all the chosen sites. Writing
$d_i=(x_i,y_i)$ and $\lambda=(X,Y)$, put
\[
 (z_i,w_i)=
 \begin{cases}
   (\ee(Xx_i/Q),\ee(Yy_i/Q)) & |a|\ne|b|,\\
   (1,\ee((Xx_i+Yy_i)/Q)) & a=b.
 \end{cases}
\]
Write $I$ for the retained sites. When $a=b$ let $\mathcal B$ consist
of the positive integers $|q_s-q_t|$ for distinct $s,t\in I$.
Otherwise let $\mathcal B$ consist of the absolute determinants
\[
 \left|\det\begin{pmatrix}
   p_s-p_t & q_s-q_t\\ p_v-p_t & q_v-q_t
 \end{pmatrix}\right|
 \qquad(s,t,v\in I\text{ distinct}).
\]
They are positive integers. Indeed, up to reflections and scaling
the points lie on a strictly convex or strictly concave power
curve, since the sites have the same parity and $|a|\ne|b|$.

For any $i\ne i'$, prescribing $w_i/w_{i'}$ puts the solutions
in a single lattice translate of the required form. In fact
a fixed within-row difference $(v,0)\ne0$ gives $a^{-s}Xv\in\Z$
at one fixed site. The ratio fixes $Y(y_i-y_{i'})$ modulo $Q\Z$
in the nonscalar case, and fixes
$X(x_i-x_{i'})+Y(y_i-y_{i'})$ modulo $Q\Z$ in the scalar case.
These constraints are independent since $y_i\ne y_{i'}$.

Suppose no finite cover as in the lemma exists. We can choose
$r$ solutions $\lambda_1,\ldots,\lambda_r$ so that, writing
\[
 U_\sigma=\prod_{j=1}^r z_{\sigma(j)}(\lambda_j),\qquad
 V_\sigma=\prod_{j=1}^r w_{\sigma(j)}(\lambda_j)
\]
for permutations $\sigma$, we have
$(V_\sigma/V_\tau)^h\ne1$ whenever $\sigma\ne\tau$ and $h\in\mathcal B$.
At step $j$ impose just the conditions for which $j$ is the
last index where $\sigma$ and $\tau$ differ. All later factors
cancel and the earlier ones are fixed. This excludes only finitely
many values of the ratios considered above.

For each $s\in I$ the matrix with entries
$z_i(\lambda_j)^{p_s}w_i(\lambda_j)^{q_s}$ has zero determinant,
by the prescribed equation. Its signed expansion involves the terms
$U_\sigma^{p_s}V_\sigma^{q_s}$. For this choice of solutions, the
number of distinct ratios of terms occurring in minimal vanishing
subsums as $s$ varies is bounded in terms of $r$ alone.
Indeed, divide a minimal subsum by one term and
apply~\cite[Theorem~1.1]{ESS} with coefficients in $\{1,-1\}$.
For a two-term subsum the ratio is determined by the signs.
The tuple of ratios belongs to a product of at most $r!-1$ copies
of the group generated by the $2r!$ numbers $U_\sigma,V_\sigma$.
The rank and the number of subsums are both bounded in terms of $r$.

For fixed $\sigma\ne\tau$ any given value of
$(U_\sigma/U_\tau)^{p_s}(V_\sigma/V_\tau)^{q_s}$ occurs at most twice.
Three occurrences would give two relations by division, and
eliminating $U_\sigma/U_\tau$ would give $(V_\sigma/V_\tau)^h=1$
for some $h\in\mathcal B$. When $a=b$, $U_\sigma=1$ and two
occurrences already contradict the choice of the solutions.
Thus $|I|$ is bounded solely in terms of $r$. Taking $R_0$ twice
this bound proves the lemma.
\end{proof}

\subsection{Integrality for scalar expansions}\label{sec:planarfrac}

For a scalar matrix, Taylor expansion first restricts the
possible anchors to a line. We then use the preceding lemma
to recover an entire tail of the projected digit process
if the expansion is not integral.

\begin{proposition}\label{planarrational}
For a planar scalar expansion $aI_2$, spectrality implies $a\in\Z$.
\end{proposition}
\begin{proof}
Suppose, towards a contradiction, that $a\notin\Z$.
Use the moving test with any fixed $v\ne0$. Almost surely $S$
lies on a line through zero. Indeed, if two independent fixed
$\gamma,\gamma'$
give zeros at $j$ in addition to zero, Taylor's formula and the bounded
second derivatives of the mask give
$\|\nabla M_D(a^{-j}\lambda)\|=O_{\gamma,\gamma'}(|a|^{-j})$.
Since $M_D(a^{-j}\lambda)=0$, the tested $j$th factor is bounded
by a constant times this gradient norm. The sum of squares of the
other factors over all frequencies is $m$ by Lemma~\ref{tracelemma}.
This event therefore has probability tending to zero. The limiting
probability is zero for each fixed pair, and there
are only countably many pairs.

If $S$ is finite with positive probability, Lemma~\ref{movingspaces}
and the finite witnesses give constant factors at $s=1,2$ with
positive lower limiting probability. For such a nonzero $\lambda$
both $a^{-s}\ip{\lambda}{u}$, $s=1,2$, are integers for every
$u\in D-D$. A nonzero pairing gives $a\in\Q$ by division.
The first site alone puts these frequencies in a fixed lattice
by two independent differences, contradicting \eqref{fixedgroupvanish}
since $a\notin\Z$.

Thus $S$ is infinite. There are only countably many possible
lines through nonzero anchors. Fix $L=\R e$ and $m$ distinct
members of $S$ on this line on an event of positive probability
where $S\subseteq L$. Lemma~\ref{smalldet} gives separate vanishing
on the rows of equal $\ip{e}{d}$ at the moving site, so each row
has at least two digits. At the same time we can require the
factors at sites $1,2$ to be row-constant by Lemma~\ref{movingspaces}.
Some within-row difference $u$ has $\ip{\lambda}{u}\ne0$ by the
separate vanishing. Thus $a^{-s}\ip{\lambda}{u}$, $s=1,2$, are
nonzero integers, again giving $a\in\Q$.

Rotate the coordinates so that $L$ is vertical. On our event
$U_s\subseteq\mathcal R$ for the row space $\mathcal R$.
There are almost surely at most $R_0$ proper inclusions.
Otherwise fix $R_0+1$ sites and witnessing lists on a subevent
of positive probability. Lemma~\ref{rowexceptions} puts the
frequencies realizing these lists in finitely many lattice
translates, contradicting \eqref{fixedgroupvanish}.
Consequently $U_s=\mathcal R$ for all $s>n_0$ on a subevent
of positive probability for some fixed $n_0$. Lemma~\ref{rowtail}
gives $a\in\Z$, a contradiction.
\end{proof}

\section{Separation for scalar powers}\label{sec:algline}

In this section $A=aI_2$ and $D-D$ spans the plane.
By Proposition~\ref{planarrational}, $a$ is an integer.
Identifying vectors with real linear functionals, we put
\[
 V=\{f:f(D-D)\subseteq\Q\}.
\]
Our aim is to find a nonzero $f\in V$ and to control the word
differences in its kernel. We first examine what completeness
would imply on a line with incommensurate projected digits.

\subsection{A restriction on the span of a line of frequencies}

Let $e$ be a unit vector, $L=\R e$, $F=\Lambda\cap L$ and
$\mathcal K(F)=\overline{\Span}\{x_\lambda:\lambda\in F\}$.
As before, $0\in\Lambda$. For a partition $\mathcal P$ of $D$,
a $\mathcal P$-cylinder function depends only on the classes of
finitely many digits. Write $\mathcal G_{\mathcal P}$ for the
$\sigma$-algebra generated by the classes at all sites. We say
that a zero splits over $\mathcal P$ when the sum of the phases
vanishes separately on each class.

\begin{lemma}\label{scalarconditional}
Suppose that $e(D-D)$ is not contained in any cyclic subgroup
of $\R$. Let $h$ be a centered, normalized linear digit test as in
Subsection~\ref{sec:movingspaces}, and set $H_j=h(\omega_j)$.
If $\lambda_0\in F$ satisfies
\begin{equation}\label{scalarlineweight}
 \limsup_{j\to\infty}\sum_{\lambda\in F}
       |\ip{H_jx_{\lambda_0}}{x_\lambda}|^2>0,
\end{equation}
then for some $t\in e(D-D)\setminus\{0\}$ the partition
\[
 \mathcal P_t:\qquad d\sim d'
             \quad\Longleftrightarrow\quad e(d-d')\in t\Q
\]
satisfies
\begin{equation}\label{scalarconditionalzero}
 \E\big[x_\gamma\overline{x_{\lambda_0}}\mid
              \mathcal G_{\mathcal P_t}\big]=0
                  \qquad(\gamma\in F\setminus\{\lambda_0\}).
\end{equation}
\end{lemma}

\begin{proof}
Translate the spectrum by $-\lambda_0$, so we may take
$\lambda_0=0$. Pass to a limit of the moving laws with the
indicator of $\lambda\in L$ recorded, choosing a subsequence
on which this event has positive limiting probability.
On this event $S$ is infinite almost surely. Otherwise
Lemma~\ref{movingspaces} would give a nonzero frequency in $L$
with constant first factor, contrary to the hypothesis on $e$.
The Taylor argument at the start of the proof of
Proposition~\ref{planarrational} places $S$ on a line $L'$ through
zero. This line cannot be $L$. Indeed, $m$ distinct anchors
on $L$ give separate vanishing on the rows of equal $e(d)$ at
the moving site by Lemma~\ref{smalldet}, while the sampled factor
is constant on those rows.

Fix $L'\ne L$ and $m$ members of $S$ there on a subevent of positive
probability. A row for $L'$ contains a nonzero difference $u$
by separate vanishing. Put $t=e(u)\ne0$. Fix
$\gamma\in F\setminus\{0\}$. Since $\gamma\notin L'$, on a
further subevent of probability $p>0$ there is a zero against
$\gamma$ at some fixed site $s$. For each fixed $N\ge s$,
Lemma~\ref{movingspaces} and its finite witnesses give lower
limiting probability at least $p$ along the subsequence for
the simultaneous conditions
\[
 \lambda=\tau e,\qquad k:=\tau t\in a^N\Z,\qquad
             x_s(\lambda)\perp x_s(\gamma).
\]
Indeed the factors are constant on the rows for $L'$ at the
first $N$ sites. The finite conditions include the indicator of
membership in $L$ and the zero at $s$. The choices of $s$ and $p$
may depend on $\gamma$, while $L'$ and $t$ are fixed.

At site $s$ the zero equation is
\[
    \sum_{d\in D}\ee\big(a^{-s}(k e(d)/t-\gamma(d))\big)=0 .
\]
For integer $k$ the arguments lie in a fixed finite-dimensional
rational space. By the unit equation observation in
Subsection~\ref{sec:patterns}, the ratios within minimal vanishing
subsums form a finite set. For two letters in different
$\mathcal P_t$-classes, the ratio takes distinct values at
distinct integers $k$, since $a^{-s}e(d-d')/t$ is irrational.
Hence, with only finitely many exceptions, the equation splits
over $\mathcal P_t$. Each exceptional frequency has zero moving
mass for all sufficiently large $j$.

We also need $x_s(\lambda)$ to be constant on each such class.
Fix a pair with $e(d-d')/t=b/q\in\Q$, $q\ge1$.
Writing $k=a^N l$, the phase ratios at $i=s,\ldots,N$ are
\[
                  \ee(a^{N-i}l b/q).
\]
If the ratio at $s$ is nontrivial, all these ratios are nontrivial,
since each earlier one is an integral power of each later one.
For fixed $l\bmod q$ they are prescribed. In $K$ the squared
norm of the projection of $1$ onto the hyperplane
$z(d)=\zeta z(d')$ is $1-|1-\zeta|^2/(2m)$ for $|\zeta|=1$.
For nontrivial $q$th roots this is at most $1-c_q<1$.
Projecting $H_j$ onto the product of these hyperplanes and using
Bessel's inequality for $j>N$ bounds the exceptional mass by
$q(1-c_q)^{N-s+1}$, with no exception if $q=1$.
Take $N$ large enough that the sum of these bounds over all
within-class pairs is less than $p/2$. With this $N$ fixed, take
$j>N$ sufficiently large along the subsequence. The simultaneous
conditions then have mass greater than $3p/4$, and the finitely
many exceptional frequencies for splitting have zero mass.
Some frequency therefore realizes both splitting and class constancy
at $s$. Dividing out its constant phase in each class shows that the sums of
$x_s(\gamma)$ vanish on every class. Independence gives
\eqref{scalarconditionalzero}. The line $L'$ and $t$ were fixed
before $\gamma$ was chosen.
\end{proof}

We now use \eqref{scalarconditionalzero} to construct orthonormal
families in $\mathcal K(F)^\perp$. A multiplier at a single site, chosen
separately for each frequency, suffices.

\begin{lemma}\label{scalarlinecylinder}
Suppose that $e(D-D)$ is not contained in any cyclic subgroup of
$\R$. Let $\mathcal P$ be a partition of $D$ such that some centered
linear digit test has a nonzero conditional mean given the class.
There is no $g\in\mathcal H$ with $\E g\ne0$ such that
\[
     g\psi\in\mathcal K(F)\qquad
           \text{for every $\mathcal P$-cylinder function $\psi$}.
\]
\end{lemma}
\begin{proof}
Suppose such a $g$ exists. Choose a normalized centered linear
test $h$ and a class function $\varphi$ with $\ip{h}{\varphi}\ne0$.
Write $\varphi_j=\varphi(\omega_j)$ and let $F_0$ consist of
those $\lambda\in F$ for which $\ip{g\psi}{x_\lambda}\ne0$
for some $\mathcal P$-cylinder function $\psi$. In particular
$0\in F_0$. For each such $\lambda$ and $\psi$,
\[
 \ip{H_j x_\lambda}{g\psi\varphi_j}
      \longrightarrow \ip{h}{\varphi}\ip{x_\lambda}{g\psi}\ne0
\]
by independence and approximation by cylinder functions.
Since $g\psi\varphi_j\in\mathcal K(F)$ with uniformly bounded
norm, \eqref{scalarlineweight} holds at $\lambda$. Assign to each
$\lambda\in F_0$ one of the finitely many $t$ supplied by
Lemma~\ref{scalarconditional}, and denote the corresponding
classes of frequencies by $F_t$.

For each $t$ let $b_t$ be the centered and normalized conditional
mean of $e(d)$ given $\mathcal P_t$. This is well defined. If all
class means agreed, every $e(d)$ would differ from that common mean
by an element of $t\Q$, giving commensurability by finiteness.
In particular $\E[b_t(d)e(d)]>0$. Choose $c>0$ so that $M_D$
is nonzero on the ball of radius $c$ about zero. Taylor's formula
and finiteness of the set of $t$ give $0<\epsilon<c$ and $c_1>0$ with
\[
   \big|\E[b_t(d)\ee(-r e(d))]\big|\ge c_1
       \quad\text{if}\quad \epsilon/|a|<|r|\le\epsilon .
\]
For $\lambda=\tau e\in F_t$ with $|\tau|\ge c|a|^j$, choose
$s=s(\lambda)>j$ so that $r=a^{-s}\tau$ lies in this range. Put
\[
             u_\lambda=x_\lambda b_t(\omega_{s(\lambda)}).
\]
For each fixed $t$ these vectors are orthonormal and belong to
$\mathcal K(F)^\perp$. Indeed, each multiplier has norm one and
mean zero. Each multiplier and the product of any two of them are
$\mathcal G_{\mathcal P_t}$-measurable, so \eqref{scalarconditionalzero}
gives all the other orthogonalities, even for different chosen sites.

Let $g_j$ be the conditional expectation of $g$ on the first $j-1$
digits. Factoring out site $s(\lambda)$, at which $g_j\varphi_j$
is constant, gives
\begin{equation}\label{scalarcomparison}
 c_1|\ip{g_j\varphi_j}{x_\lambda}|
 \le |\ip{g_j\varphi_j}{u_\lambda}|
 =|\ip{(g_j-g)\varphi_j}{u_\lambda}|.
\end{equation}
Here the original single-site factor has modulus at most one, and
$g\varphi_j\in\mathcal K(F)$. Apply Bessel's inequality separately
for each $t$ and once more to replace $g_j$ by $g$ on the left.
Since $\|g_j-g\|\to0$, we obtain
\[
 \sum_{\lambda\in F_0,\ \|\lambda\|\ge c|a|^j}
      |\ip{g\varphi_j}{x_\lambda}|^2
     \le C\|\varphi\|_\infty^2\|g_j-g\|^2\longrightarrow0 .
\]
But $g\varphi_j$ has its basis expansion in $F_0$ and every nonzero
coefficient of $H_j$ requires $\|\lambda\|\ge c|a|^j$ by the moving
zero. Cauchy--Schwarz contradicts the nonzero limiting pairing
above for $\lambda=0$ and $\psi=1$.
\end{proof}

\subsection{Detecting differences in the kernel of a projection}

We use the preceding obstruction to find a projection with
commensurate digit differences. If that projection has a collision,
we apply the same argument to a test that distinguishes the two
letters in question.

\begin{lemma}\label{scalarkernel}
Suppose $0\ne w\in D-D$ and $f(w)=0$ for every $f\in V$.
Then $V\ne\{0\}$ and the digit differences in $\R w$ are
rational multiples of $w$.
\end{lemma}
\begin{proof}
Write $w=d-d'$ and choose a centered normalized linear test $h$
with $h(d)\ne h(d')$. The moving law gives positive mass, bounded
away from zero, to
\begin{equation}\label{scalarmark}
       |x_j(\lambda)(d)-x_j(\lambda)(d')|\ge\delta
\end{equation}
for some $\delta>0$. Indeed take $b=\one_{\{d\}}-\one_{\{d'\}}$
on the digit space. The sum of the squared coefficients of
$b(\omega_j)$ outside \eqref{scalarmark} is at most $\delta^2/m$
by Lemma~\ref{tracelemma}. Apply Cauchy--Schwarz to the expansion
of $\ip{h}{b}\ne0$ and take $\delta$ small.

Record this indicator in the moving limit and work on its positive
event. If $S$ were finite with positive probability there, a constant
first factor would give $\lambda\in V$, contrary to the mark.
Thus $S$ is infinite and lies on a line $L=\R e$ by the Taylor
argument of Proposition~\ref{planarrational}. Fix this line and
$m$ of its anchors on a subevent of positive probability.
As before there is separate vanishing at the moving site on the
rows of equal $e(d)$, and row constancy at the first site by
Lemma~\ref{movingspaces}, simultaneously at some finite stage.
In particular every row contains at least two digits. For the
frequency at that stage, $\lambda(u)\in a\Z$ on all within-row
differences $u$, with at least one nonzero value by separate
vanishing. These differences are parallel, so they are commensurate.
If $e(D-D)$ is commensurate then a nonzero multiple of $e$
belongs to $V$, hence $e(w)=0$ and the lemma follows.

Suppose instead that $e(D-D)$ is incommensurate. Rotate so
that $L$ is vertical. On the chosen event $U_s\subseteq\mathcal R$
for the row space $\mathcal R$. If at most $R_0$ inclusions
were proper almost surely, then $U_s=\mathcal R$ for every $s>n_0$
on some positive subevent with fixed $n_0$. This would give
commensurability by Lemma~\ref{rowtail}. Thus we may fix $R_0+1$
sites with proper inclusions and their finite witnessing lists
on a positive subevent. By Lemma~\ref{rowexceptions} the
frequencies realizing the lists belong to finitely many
lattice translates.

Pass to a further joint limit recording membership in all the
resulting translates and in every coset $\lambda_*+H$ contained
in one of them, with $\lambda_*\in\Lambda$ and $H$ a subgroup of its
underlying lattice. These are countably many since every subgroup
is finitely generated. The marginal limit of the earlier indicators
is unchanged. The finite
witnesses force membership in the union of the listed translates
also in the limit. Choose a recorded coset $\lambda_*+H$ of least
rank whose membership event intersects our subevent in a set
$E$ of positive probability. Every coset of a subgroup of $H$ of smaller
rank inside $\lambda_*+H$ has zero mass on $E$, since it either meets
$\Lambda$ and was recorded, or is empty of sampled frequencies.
Define a partition $\mathcal P$ by
\[
 d_1\sim d_2\quad\Longleftrightarrow\quad
       \xi(d_1-d_2)\in\Q\quad\text{for every }\xi\in H.
\]
Within this coset, for every fixed anchor $\gamma$ and site $s$,
a zero against
$\gamma$ there splits over $\mathcal P$ except on a finite union
of smaller-rank cosets. Indeed the arguments of the phases for
$\lambda\in\lambda_*+H$ lie in a fixed finite-dimensional rational
space, since $H$ is finitely generated. The unit equation
observation in Subsection~\ref{sec:patterns} gives only finitely
many ratios within minimal vanishing subsums. Prescribing such a
ratio between different classes restricts $\lambda$ to a coset
of the kernel of
$\xi\mapsto\ee(a^{-s}\xi(d_1-d_2))$ on $H$. Its image is infinite
by the definition of $\mathcal P$, proving the rank drop.

Let $\mathcal B$ be the closed span of $\psi x_\gamma$ over
$\gamma\in\Lambda\setminus F$ and all $\mathcal P$-cylinder functions
$\psi$. We claim that $1\notin\mathcal B$. Indeed, each of the finitely
many anchors in any finite sum $b_0$ of these generators has a
fixed zero on $E$ by Lemma~\ref{movingspaces}. On a subset of $E$
of probability at least $\Prob(E)/2$ they all have such zeros in
a common finite range, and the smaller-rank exceptions just
described have zero mass on $E$. Membership in $\lambda_*+H$,
the indicated zeros in this range and exclusion of their exceptional
cosets involve only finitely many indicators. Their event contains
a subset of $E$ of mass at least $\Prob(E)/2$, so we can transfer
the finite conditions without transferring $E$ itself.
For $j$ beyond this range and all sites used in $b_0$, these
conditions force $\ip{H_j b_0}{x_\lambda}=0$ on a set of moving
mass at least $\Prob(E)/3$ along the subsequence. The split sums persist under multiplication
by $\psi$, as is seen by expanding it in class indicators.
Parseval now bounds $\|h\|_\infty\|1-b_0\|$ away from zero.
Consequently $g=\operatorname{proj}_{\mathcal B^\perp}1$ has
nonzero mean and $g\psi\in\mathcal K(F)$ for every such $\psi$,
since $\mathcal B$ is invariant under these multipliers and
their adjoints.

If $\xi\in H$ had an irrational value on some digit difference,
the class means of $\xi(d)$ could not all be equal. Within each
class the deviations from its mean are rational. The centered
test from $\xi$ would therefore contradict
Lemma~\ref{scalarlinecylinder}. It follows that $H\subseteq V$.
But then $\lambda(w)=\lambda_*(w)$ throughout the coset, so the
left side of \eqref{scalarmark} tends uniformly to zero there.
This final contradiction proves the lemma.
\end{proof}

\begin{proposition}\label{planemain}
If $A$ has a scalar power, then the defining system satisfies the OSC.
\end{proposition}
\begin{proof}
By blocking and Proposition~\ref{planarrational} we may assume
$A=aI_2$ with $a\in\Z$. If $V=\{0\}$, any nonzero digit difference
contradicts Lemma~\ref{scalarkernel}. Choose $0\ne f\in V$.
If $V$ contains two independent functionals, clearing denominators
in their evaluations on $D-D$ gives \eqref{sep} at once.

Otherwise every element of $V$ vanishes on $\ker f$. After rescaling
$f$ we have $f(D-D)\subseteq\Z$, hence $f(\Delta)\subseteq\Z$
since $a\in\Z$. For the remaining differences take the
block alphabets $D_n$ from Subsection~\ref{sec:prelim-reduction}.
The space $V$ is unchanged by blocking, since $D-D\subseteq
D_n-D_n$ and $a$ is integral. If a nonzero difference
$w\in\ker f$ occurs at some level, it occurs at every subsequent
level by nesting. Lemma~\ref{scalarkernel} for these block systems
puts every difference in $\ker f$ in the rational line $\Q w$.
All differences also belong to the finitely generated additive
group generated by $D-D$. Its intersection with $\Q w$ is
a finitely generated subgroup of $\Q w$, hence equals $\Z v$ for
some $v\ne0$ by clearing the finitely many denominators. This gives
\eqref{sep} also in the kernel.
\end{proof}

\section{Nonscalar expansions}\label{sec:nonscalar}

\subsection{Moving derivative tests}\label{sec:matrixderivative}
Use the moving law and limiting indicators of
Subsection~\ref{sec:movingspaces}. At a mask zero
$\xi=(A^{-j})^T\lambda$ we have
$z_j=|c_v|\,|\partial_v M_D(\xi)|/(2\pi)$.
We can therefore test any fixed finite subset of $S$ at
arbitrarily large $j$ with this derivative bounded away from
zero, as explained there.

\begin{lemma}\label{matrixgeometry}
The following restrictions hold in the indicated coordinates.
\begin{enumerate}
\item If $A=\operatorname{diag}(\alpha,\beta)$,
$|\alpha|\ne|\beta|$, the test in either coordinate has the following
property. Almost surely, if $S$ is infinite, it is contained in
the other coordinate axis. If this happens with positive probability,
the expansion on the tested coordinate is rational.
\item For $A=\left(\begin{smallmatrix}a&1\\0&a\end{smallmatrix}\right)$
and the second-coordinate test, $S$ is finite almost surely.
\item If $A$ is a scalar times a rotation through an irrational
multiple of $\pi$, then $S$ is finite almost surely for either test.
\end{enumerate}
\end{lemma}
\begin{proof}
For (1) we may test the first coordinate, interchanging coordinates
if necessary. Work on the full probability event on which each finite
list of anchors in $S$ can be realized for arbitrarily large $j$
with $|\partial_1M_D(\xi)|$ bounded away from zero, where
$\xi=(A^{-j})^T\lambda$. An anchor $(x,y)$ gives a zero at
$\xi-(\alpha^{-j}x,\beta^{-j}y)$. Two anchors with the same $y$
must have the same $x$. Otherwise subtract the two zero equations and
divide by the nonzero difference of their first coordinates in
frequency space. Bounded second derivatives give
$|\partial_1M_D(\xi)|=O(|\alpha|^{-j}+|\beta|^{-j})$. This contradicts the choice of realizations.

We claim that $S$ has fewer than $m$ distinct first coordinates.
Otherwise choose $m$ anchors $(x_i,y_i)$ with distinct $x_i$.
The $y_i$ are also distinct. Along a subsequence of fixed parity
write $\alpha^{-j}=\sigma_1 t^\kappa$, $\beta^{-j}=\sigma_2 t$,
where $t=|\beta|^{-j}$, $\kappa=\log|\alpha|/\log|\beta|\ne1$
and the signs are fixed. The simultaneous zeros imply
\[
  \det\big[\ee(-\sigma_1t^\kappa x_i d_1-\sigma_2 t y_i d_2)
                     \big]_{i,\ d=(d_1,d_2)\in D}=0 ,
\]
since the matrix annihilates the column of phases at $\xi$.
The determinant has a convergent expansion in powers
$t^{p+\kappa q}$, $p,q\ge0$. The exponents are locally finite, so
vanishing along a sequence tending to zero forces every coefficient
after collecting equal powers to vanish. Hence the determinant
vanishes for all positive $t$, and by analytic continuation also
for $t=R\exp(\mathrm i\theta)$ on the principal branch.

Choose a small $\theta>0$ with $\sin\theta,\sin(\kappa\theta)>0$.
The logarithm of the modulus of a term assigning digits
$d(i)$ to the anchors is
\[
 2\pi R^\kappa\sin(\kappa\theta)\sum_i\sigma_1 x_i d(i)_1
   +2\pi R\sin\theta\sum_i\sigma_2 y_i d(i)_2 .
\]
For $\kappa>1$ the rearrangement inequality shows that the first sum
is maximized by matching the ordered $\sigma_1 x_i$ with the ordered
first digit coordinates. Only permutations within ties of the latter remain. In each tied group the second coordinates
of the digits are distinct, so ordering them against the
$\sigma_2 y_i$ maximizes the second sum uniquely. Thus exactly one
term dominates as $R\to\infty$, a contradiction. For $\kappa<1$
maximize the second sum first and apply the same argument.

If $S$ is infinite, choose $m$ anchors with a common first
coordinate $x_0$. At any large simultaneous realization,
Lemma~\ref{smalldet} gives separate vanishing on every row of
equal second digit coordinate at $\xi-(\alpha^{-j}x_0,0)$.
The mask therefore vanishes at $\xi-(\alpha^{-j}x_0,\beta^{-j}y)$
for every $y$. Adjoin any anchor $(x,y)$ to the list. Comparing
the two zeros with the same second decrement as above gives
$x=x_0$. Since $0\in S$, this proves $x_0=0$.

In either coordinate, if $S$ is infinite on the other axis with
positive probability, choose a fixed list of $m$ distinct members
on an event of positive probability. Lemma~\ref{smalldet} forces
separate vanishing at the moving site on rows of equal untested
coordinate. By Lemma~\ref{movingspaces} we can simultaneously
require row agreement at the first two sites. Some within-row
difference $u$ has nonzero evaluation at the moving position.
It is parallel to the tested axis. The two evaluations
$\ip{\lambda}{A^{-s}u}$, $s=1,2$, are nonzero integers and their
ratio is precisely the expansion on the tested coordinate.

In (2), the moving frequency decrement for $\gamma=(x,y)$ is
$a^{-j}(x,y-jx/a)$. Divide the first order Taylor identity by
$j a^{-j}$ to obtain $x=0$ for every $\gamma\in S$.
If $S$ is infinite, $m$ fixed elements on this vertical line
force all row sums at the moving position to vanish separately
at each fixed value of the second digit coordinate. This would
annihilate the very derivative being tested, which is impossible.

In (3), any two independent fixed anchors in $S$ would force the
whole gradient to tend to zero, by applying the first order Taylor
formula to both decrements and using that their normalized matrix
has bounded inverse. If $S$ were infinite with positive probability,
we could fix $m$ distinct collinear anchors $c_i e$ on such an event.
For a dilation factor $\rho>1$, the projected coordinates
$r_{d,j}=\rho^j\ip{e}{A^{-j}d}$ are bounded and pairwise distinct
for all large $j$. Indeed, for each pair equality can occur at most
once by irrational rotation. Lemma~\ref{smalldet} with $t=-\rho^{-j}$
makes the matrix of the $m$ zero equations invertible, a contradiction.
\end{proof}

\subsection{Integer eigenvalues}

We use an elementary observation about a projected digit. If
the phase factors at site $j$ sum to zero on every row of equal
second coordinate with moving probability tending to one, the
centered first-coordinate test $h$ has mean zero on every row.
Indeed, let $P$ be the basis projection onto the frequencies
with this vanishing property. For every function $f$ of the
second coordinate,
\[
 |\ip{h}{f}|=|\ip{(I-P)H_j}{f(\omega_j)}|
                         \le\|(I-P)H_j\|\,\|f\|.
\]
The right side tends to zero. The same conclusion holds along
a subsequence.

\begin{proposition}\label{integers}
If both eigenvalues are integers, the OSC holds.
\end{proposition}
\begin{proof}
Scalar powers have been treated in Proposition~\ref{planemain}.
After a linear change of coordinates we have either a diagonal
matrix with unequal eigenvalue moduli or a Jordan block
$A=\left(\begin{smallmatrix}a&1\\0&a\end{smallmatrix}\right)$.
We first find a coordinate with commensurate digit differences.

In the diagonal case, write $A=\operatorname{diag}(a,b)$ and
test the first coordinate. If $S$ is finite with positive
probability, a nonzero $\lambda=(X,Y)$ has constant factors at
sites $1,2$ by Lemma~\ref{movingspaces}. For every $u\in D-D$,
\[
       a^{-s}Xu_1+b^{-s}Yu_2\in\Z\qquad(s=1,2).
\]
Rational inversion gives $Xu_1,Yu_2\in\Q$, so a coordinate
with nonzero frequency has commensurate differences.
Otherwise $S$ is almost surely infinite on the second axis.
Lemma~\ref{smalldet} gives separate vanishing on every row
with probability tending to one along the subsequence.
Indeed the events prescribing $m$ distinct such anchors form
a countable cover up to a null set, and we may first take
a finite subcover up to arbitrarily small probability.
By Lemma~\ref{movingspaces} there is also a realization with
first-site row constancy. Separate vanishing gives $X\ne0$,
so all within-row first-coordinate differences belong to
$(a/X)\Z$. The observation above gives the same first-coordinate
mean on every row. Subtracting that mean, every first coordinate
belongs to $(a/X)\Q$ by averaging within its row. Finiteness
gives commensurability.

For the Jordan block the second-coordinate test has finite $S$
almost surely. With constant factors at sites $1,2$ we get
\[
 a^{-s}\big(Xu_1+(Y-sX/a)u_2\big)\in\Z\qquad (s=1,2).
\]
Subtracting after multiplication by $a^s$ gives $Xu_2\in\Q$.
If $X=0$, then $Y\ne0$ and $Yu_2\in\Q$ instead. Thus the
second coordinate always has commensurate differences in this case.

Interchanging coordinates in the diagonal case if needed, the
second coordinate now separates all word differences off the
horizontal axis uniformly from zero. To handle the axis,
apply the first-coordinate test to $(A^n,D_n)$ at any level
where a horizontal pair exists. We check that an infinite
$S$ must be vertical also for the Jordan block with this test.
Write $A^n=\left(\begin{smallmatrix}c&d\\0&c\end{smallmatrix}\right)$,
$d\ne0$. Two independent anchors in $S$ force the gradient
at the moving zero to tend to zero by Taylor's formula.
Indeed, the decrements are $c^{-j}(x,y-jdx/c)$ for an anchor
$(x,y)$, so after division by $c^{-j}$ the two errors are
$O(j^2|c|^{-j})$ and inversion costs $O(j)$. Thus an infinite
$S$ lies on a line. If the line has direction $(x,y)$ with
$x\ne0$, the numbers
\[
       \big(xu_1+(y-jdx/c)u_2\big)/j,\qquad u\in D_n ,
\]
are bounded and pairwise distinct for all large $j$. Applying
Lemma~\ref{smalldet} with parameter $-jc^{-j}$ to $|D_n|$
anchors contradicts the moving zero equations.

For either matrix the moving law for the block alphabet gives
positive mass bounded away from zero to $X\ne0$. Indeed, the
contrast of the two horizontal letters has nonzero inner product
with the test and is orthogonal to all basis elements with $X=0$.
Record this event in the limit. Both finite $S$ and infinite
vertical $S$ give first-site row constancy by
Lemma~\ref{movingspaces}. Therefore some $X\ne0$ takes every
horizontal difference of $D_n$ to an integer after division by
the first diagonal entry of $A^n$.

Fix a nonzero horizontal difference $w$ at any level, if one
exists. Nesting now puts every horizontal word difference in
$\Q w$. They all belong to the finitely generated additive
group generated by $D-D$ and $A(D-D)$, by Cayley--Hamilton.
Its intersection with $\Q w$ is cyclic by the same denominator
argument as in Proposition~\ref{planemain}. This proves \eqref{sep}.
\end{proof}

\subsection{Two integral endpoints}\label{sec:osc_rec}

The next observation will be used twice, first on a rounded
sequence of digit evaluations and then on a difference of
frequencies. Only the two endpoints need to be integral.

\begin{lemma}\label{recgrowth}
Let $S\in GL_r(\Q)$, $r\le2$, have no algebraic-integer eigenvalue.
If $0\ne v\in\Z^r$ and $S^Nv\in\Z^r$ for some $N\ge1$, then
\[
                         \|v\|\ge c_S\,2^{N/2}.
\]
\end{lemma}
\begin{proof}
If $Sv=cv$, then $c$ is rational with denominator at least two.
Its denominator to the power $N$ divides every coordinate of $v$.
Otherwise $r=2$. Fix $d\in\N$ with $dS$ integral. Both
$B=[v,dSv]$ and $S^NB$ are integral. Put $H=|\det B|>0$.
Then $H\det(S)^N$ and the entries of $HS^N$ are integral, by
taking determinants and using the adjugate of $B$, respectively.
If $\det S\notin\Z$ this gives $H\ge2^N$. If $\det S\in\Z$, then
$\operatorname{tr}S$ has denominator $b\ge2$, since otherwise the
characteristic polynomial would be monic integral. Writing
$t_k=\operatorname{tr}(S^k)$ gives $t_0=2$ and
$t_{k+2}=t_1t_{k+1}-(\det S)t_k$. Thus $t_N$ is a monic
polynomial of degree $N$ in $t_1$ with integer coefficients,
so its denominator is exactly $b^N$. Thus $H\ge2^N$ also in this case. Now use
$H\le C_S\|v\|^2$.
\end{proof}

We identify a frequency with a real linear functional, and put
$T\lambda=\lambda\circ A$. Write $L_u(\lambda)=\lambda(u)$.
We shall sample the original process at sites $ds$ for a fixed
positive integer $d$. On a $T$-invariant frequency space $W$ put
$S=T^d|_W$, using $S$ for this matrix only in the next two
subsections. Use a norm on $W$ with $\|S^{-1}\|<1$, obtained for
example by taking $\sup_{k\ge0}\rho^{-k}\|S^{-k}\lambda\|_2$
for $\rho$ between the spectral radius of $S^{-1}$ and one.

\begin{lemma}\label{recdecay}
Suppose $S$ is rational in some basis of $W$, $\dim W\le2$,
and has no algebraic-integer eigenvalue. Fix $\sigma>0$ and
$K\log(1/\|S^{-1}\|)>1$. If
\begin{equation}\label{recstate}
        e^{\sigma n/2}\le\|S^{-n}\lambda\|\le e^{\sigma n},
        \qquad\lambda\in W ,
\end{equation}
then, for $J=\{n+1,\ldots,n+\lceil K\sigma n\rceil\}
\setminus\{s:ds=j\}$, uniformly in $j$,
\[
    \sum_{s\in J}\big(1-|M_D(S^{-s}\lambda)|^2\big)
                            \ge c\log n-C_\sigma .
\]
\end{lemma}
\begin{proof}
Let $N$ be the last index with $\|S^{-N}\lambda\|\ge1$. By
\eqref{recstate}, for large $n$,
\[
 \sigma n/(2\log\|S\|)\le N+1-n,\qquad N\le n+\lceil K\sigma n\rceil .
\]
Call $n<s\le N$ good if every $L_u(S^{-s}\lambda)$, $u\in D-D$,
is within $\varepsilon$ of an integer. A bad site gives a fixed
positive loss by comparing the two phases for one such $u$.

In a good run of length $l>r=\dim W$ ending at $i$, choose $u$
with $|L_u(S^{-i}\lambda)|\ge c_D>0$ by full span.
The scalars $t_s=L_u(S^{-s}\lambda)$ satisfy
$\sum_{k=0}^r a_k t_{s-k}=0$, where $\sum_k a_k x^k$ is an
integral multiple of the characteristic polynomial of $S$.
Fix $\varepsilon<\min(c_D,1/2,1/\sum_k|a_k|)$. On every complete
recurrence window in the run the nearest integers satisfy the same
relation, since its error is an integer of modulus less than one.
The last $r$ integers, in decreasing time order, give a nonzero
vector $v$. The backward transition $B$ shifts the entries
to the left and appends the next one by the recurrence. Its last row
is $-(a_0,\ldots,a_{r-1})/a_r$, so its eigenvalues are those of $S$.
The first $r$ integers of the run in reverse order form $B^{l-r}v$. By Lemma~\ref{recgrowth},
\[
 c\,2^{(l-r)/2}\le\|v\|\le C\|S\|^{N+1-i}.
\]
Hence $l\le C'(N+1-i)$, also for shorter runs. Reading backwards
as in Subsection~\ref{sec:patterns}, a run and a preceding bad
site multiply one plus the number of sites already read by at
most $C'+2$. There are at least $c\log n-C_\sigma$ bad sites.
Omitting $ds=j$ costs at most one.
\end{proof}

\subsection{The arithmetic consequences of prefix agreement}
\label{sec:matrixend}

We first reduce the possible ratios at mask zeros to roots of
unity. We then use the resulting congruences to control the
projection of a family of orthogonal products onto constants
at the sampled sites.

For an integer $M\ge1$ we write $\Z[1/M]=\{z/M^k:z\in\Z,\ k\in\Z,\ k\ge0\}$.

\begin{lemma}\label{coloring}
Fix $M\in\N$. Let the differences of a family of frequencies lie in
a fixed finitely generated $\Z[1/M]$-module $\Gamma$. Suppose all numbers
$\ip{\xi}{A^{-j}u}$ with $\xi\in\Gamma$, $j\ge1$, $u\in D-D$,
lie in a fixed finitely generated $\Z[1/M]$-module $H\subseteq\R$.
One can color the family with a bounded number of colors so that
at every zero between frequencies of the same color, all phase
ratios within minimal vanishing subsums are roots of unity of
bounded order. Both bounds are independent of the translate.
\end{lemma}
\begin{proof}
Adjoin $1$ to the generators of $H$. By the unit equation argument
in Subsection~\ref{sec:patterns}, all the ratios in question have
representatives modulo one in a fixed finite subset of $H$.
Choose a rational basis of $\Span_\Q H$ beginning with $1$.
For a sufficiently large prime $p\nmid M$ the coordinates of
all generators and representatives have denominators prime to $p$,
and each irrational representative has a nonzero coordinate
modulo $p$ beyond the first. Color the frequencies relative to
one of them by their classes in the finite group $\Gamma/p\Gamma$.
Within a color all argument differences lie in $pH$. Hence their
representatives belong to $pH+\Z$ and must be rational, as claimed.
\end{proof}

For a finite family of unit products $z_i=v_i\otimes\bigotimes_{s\in J}x_{is}$
let $G(I)$ be their Gram matrix after projection onto constants
on $J\setminus I$. In particular $G(\varnothing)$ is the Gram
matrix of $(\prod_{s\in J}p_{is})v_i$, where $p_{is}=\ip{x_{is}}1$.
For labels $f(i)$ write
\[
       \mathcal D_f G=[\one_{\{f(i)=f(i')\}}G_{ii'}]_{i,i'} .
\]
This operation keeps the diagonal blocks and preserves positivity.
For a list of labels $f$ attached to sites $s(f)$, we have
\begin{equation}\label{gramadd}
 G(\varnothing)\ \le\
 H:=G(\varnothing)+
 \sum_f\mathcal D_f\big(G(\{s(f)\})-G(\varnothing)\big).
\end{equation}
Indeed, each difference is the Gram matrix of the vectors
$(\prod_{r\ne s}p_{ir})v_i\otimes(x_{is}-p_{is}1)$, with $s=s(f)$. If a pair agrees on just one label, its entry in $H$
is the entry of $G(\{s(f)\})$. Thus a zero at that site is restored.
Pairs with orthogonal $v$ factors contribute zero throughout.

\begin{lemma}\label{matrixlatticezero}
Let $p_j$ be the law of a centered unit one-site test at $j$,
with $0\in\Lambda$. Let $W$ be $T$-invariant of dimension $r\in\{1,2\}$.
Suppose that in some basis of $W$, $T|_W$ is rational and
$\Gamma\subseteq W$ is a finitely generated additive group with
rational coordinates. If $T|_W$ has no algebraic-integer eigenvalue,
then for $F=\lambda_0+\Gamma$, $\lambda_0\in W$, we have
\[
                  p_j(\Lambda\cap F)\le C(1+j)^{-\eta}
                  \qquad\text{for some }\eta>0 .
\]
\end{lemma}
\begin{proof}
Rescale the basis so that $\Gamma$ has integral coordinates.
Take $M$ clearing the denominators of $T^{-1}|_W$. All
$L_u(T^{-s}\xi)$ for $u\in D-D$ and $\xi\in\Z[1/M]\Gamma$
belong to the module generated over $\Z[1/M]$ by the entries
of the rows $L_u$ on $W$. Apply Lemma~\ref{coloring}. For a
same-color difference $\xi$, two unequal phases in a minimal
vanishing subsum at any zero site $k$ give
\[
        qL_u(T^{-k}\xi)\in\Z\setminus\{0\}
\]
for some $u\in D-D$ and a fixed common multiple $q$ of the orders.
Apply a rational-valued $\Q$-linear map fixing $1$ to the row
entries and clear common denominators, obtaining integral rows
$l_u$. Since $T^{-k}\xi$ has rational coordinates, we still have
$q l_u T^{-k}\xi\in\Z\setminus\{0\}$. This step acts only on
differences and leaves the real phases in the estimates unchanged.

\smallskip\noindent\emph{Choice of sites.}
Choose a step $d$ as follows. If a positive power of $T|_W$ is
scalar, take such a power. Otherwise, among the nonzero $l_u$
which are not left eigenvectors take one primitive representative
$l$ per direction. For two representatives $l,l'$ there is at
most one integer $h$ for which $l$ and $l'T^{-h}$ are parallel.
Indeed two such offsets would make $l'$ a left eigenvector of a
nonzero power of $T|_W$, hence of $T|_W$ itself, since in dimension
two each such power is a nonscalar linear combination of $I,T|_W$.
Take $d$ greater than the absolute values of all these offsets,
or $d=1$ if there are none. Put $S=T^d|_W$. Its eigenvalues are
still not algebraic integers, since a monic integral equation for
$\alpha^d$ gives one for $\alpha$.

Use \eqref{recstate} and $J$ of Lemma~\ref{recdecay} with $K$ fixed
and $\sigma$ sufficiently small. For a pair in this shell,
$\|S^{-n}\xi\|\le2e^{\sigma n}$. For a nonzero row $l_u$ with $l_u S=c l_u$,
$c$ is rational. Write $|c|=P_0/B_0$ in lowest terms, with $B_0>1$. The
nonzero integer relation at $ds$, $s\in J$, would give
\[
       P_0^s\le |q l_u\xi|\le C|c|^n e^{\sigma n},
\]
impossible for $\sigma<\log B_0$ and large $n$.
In particular the scalar case requires no labels.

For the remaining nonzero rows choose $Q$ divisible by $q$ times every
multiplicity in $l_u=c_u l$, and at $s\in J$ attach the labels
\[
                f_{s,l}(\lambda)=Q l S^{-s}\lambda\bmod 1 .
\]
For a pair of the same color every zero at a sampled site
forces agreement on a label there. Two different labels have independent rows by choice of $d$.
If a pair of distinct frequencies agreed on two labels,
$Z=S^{-n}\xi$ would have integral evaluations by two independent
rows $Q l S^{-h}$, $1\le h\le L=\lceil K\sigma n\rceil$.
Clearing denominators with $D^L$, where $DS^{-1}$ is integral,
gives a nonsingular integral matrix with absolute determinant
$M'\le\exp(C_1 L)$, since the entries grow at most exponentially
in $L$. Thus $M'Z$ and $S^n M'Z=M'\xi$ are integral.
Lemma~\ref{recgrowth} gives
\[
             c\,2^{n/2}\le M'\|Z\|\le 2\exp(C_1L+\sigma n),
\]
a contradiction if $\sigma(1+C_1K)<(\log 2)/2$.

\smallskip\noindent\emph{Projection and summation.}
Take any finite family of frequencies of one color in the shell,
with $x_{is}=x_{ds}(\lambda_i)$ and all other factors in $v_i$.
Orthogonality and the preceding uniqueness make $H$ in
\eqref{gramadd} diagonal. With at most $b$ labels per site put
$W_i=\sum_{s\in J}(1-|p_{is}|^2)$. Then
\[
 H_{ii}\le e^{-W_i}+
 b\sum_{s\in J}(1-|p_{is}|^2)e^{1-W_i}
 \le C n^{-\eta}
\]
by Lemma~\ref{recdecay}, for some $\eta>0$. The test is constant
on the sampled sites, so duality bounds its squared coefficient
mass by $\|G(\varnothing)\|$. This gives the same bound on the
whole shell after summing over colors.

Take $n_i=\lfloor(1+\delta)^i\rfloor$ with $\delta>0$ and
$\delta(\log\|S\|+\sigma/2)<\sigma/2$. The nested sets
$E_n=\{\lambda\in W:\|S^{-n}\lambda\|\le e^{\sigma n}\}$ exhaust $W$,
and $E_{n_i}\setminus E_{n_{i-1}}$ lies in \eqref{recstate}
for large $i$, since
\[
 \|S^{-n_i}\lambda\|>
 \|S\|^{-(n_i-n_{i-1})} e^{\sigma n_{i-1}}\ge e^{\sigma n_i/2}.
\]
A frequency of positive mass satisfies $M_D(T^{-j}\lambda)=0$,
so $\|\lambda\|\ge c\rho^j$ for some $\rho>1$ by expansion.
On $E_n$ we have $\|\lambda\|\le(\|S\|e^\sigma)^n$. Hence only
$n_i\ge c'j$ contribute for large $j$, and summing $C n_i^{-\eta}$
gives the claim.
\end{proof}

\subsection{A rational space of frequencies}

We now combine the moving tests with the preceding lattice estimate.

\begin{theorem}\label{matrixalmost}
If $A$ does not have two distinct rational eigenvalues, then the
OSC holds. The same conclusion holds if both eigenvalues are
integers or $A$ has a scalar power.
\end{theorem}
\begin{proof}
Propositions~\ref{planemain} and~\ref{integers} handle scalar
powers and integer eigenvalues. In the remaining cases of
the assertion choose a derivative test for which $S$ is
finite almost surely. For real eigenvalues of unequal moduli
use an irrational eigenvalue as the tested coordinate, by
Lemma~\ref{matrixgeometry}(1). For a nondiagonalizable block
use the second coordinate. Nonreal eigenvalues give a dilated
rotation through an irrational multiple of $\pi$ when no power
is scalar.

For $k\ge1$ let
\[
 V_k=\{f\in(\R^2)^*: f(A^{-s}u)\in\Q
                           \quad (u\in D-D,\ 1\le s\le k)\}.
\]
Evaluation on two independent vectors in $A^{-1}(D-D)$ embeds
$V_1$ in $\Q^2$. Thus the decreasing sequence of rational
subspaces stabilizes at some $V=V_M$. Since $T^{-1}$ maps $V$
injectively into itself it is onto. Thus $V$ is invariant under
$T$ and its elements take rational values on every $A^t(D-D)$,
$t\in\Z$. Every rational basis of $V$ is also real-linearly
independent, as is seen in the same evaluation coordinates.

The functionals taking integer values on $A^{-s}(D-D)$ for
$1\le s\le M$ form a discrete subgroup $\Gamma$ of $V$, again
by evaluation at two independent vectors. By \eqref{matrixagreement},
$p_j(\Gamma)\to1$ along the subsequence, so $V\ne0$.
In the basis above, $T$ on $W=\Span_\R V$ and the elements
of $\Gamma$ have rational coordinates.

If $\dim W=2$ and both eigenvalues are algebraic integers, the
characteristic polynomial of $T$ has integral coefficients,
since its coefficients are rational algebraic integers.
By Cayley--Hamilton the evaluations on $A^t(D-D)$ for $t\ge0$
of the two basis functionals have a common denominator, obtained
already at $t=0,1$. The two evaluations therefore give
\eqref{sep}. Otherwise, in dimension two, the possibilities are
a Jordan block with a rational noninteger eigenvalue or two
conjugate roots of an irreducible quadratic over $\Q$.
In the latter case neither is an algebraic integer and their
quotient cannot be a root of unity since no power is scalar.
Lemma~\ref{matrixlatticezero} contradicts $p_j(\Gamma)\to1$
in both cases.

If $\dim W=1$, its eigenvalue is rational and must be an
integer by the same lemma. A repeated integer eigenvalue
was already covered. Thus the tested coordinate has irrational
expansion, and $W$ is spanned by the untested coordinate
functional, with integer expansion. The untested digit
differences are commensurate by the definition of $V$.

Suppose two different words of length $n$ have the same
translation in that coordinate. They differ in the tested
coordinate at some position $r$, since exact overlaps are
excluded. On a block with $r$th site $j$ take the unit contrast
$B_j=m^{n/2}(\one_I-\one_{I'})/\sqrt2$ of the two word
indicators. It is orthogonal to every basis vector with frequency
in $W$, since the two words have identical phases at every block
offset for these frequencies. Yet
\[
 0<\frac{m^{-n/2}}{\sqrt2}|h(d_r)-h(d'_r)|
       =|\ip{B_j}{H_j}|\le\sqrt{1-p_j(\Gamma)}\longrightarrow0 .
\]
This contradiction shows that the integer coordinate alone gives
\eqref{sep}.
\end{proof}

\subsection{Two rational nonintegral eigenvalues}\label{sec:bothbad}
We now exclude two rational nonintegral eigenvalues of distinct moduli.

\begin{theorem}\label{bothbad}
A spectral planar system with full affine span cannot have two
rational nonintegral eigenvalues of distinct moduli.
\end{theorem}
\begin{proof}
Use the notation of Lemma~\ref{rowexceptions} and test the first
coordinate. Lemma~\ref{matrixlatticezero} applies to every rectangular
lattice with $W=(\R^2)^*$, using the lattice steps as basis vectors.
If $S$ were finite with positive probability,
Lemma~\ref{movingspaces} would force constant factors at sites $1,2$
with positive lower limiting probability. For each $u\in D-D$,
the two integral values $a^{-s}X u_1+b^{-s}Y u_2$ at $s=1,2$
put $Xu_1,Yu_2$ in a fixed cyclic subgroup of $\Q$ by rational
inversion. Full span then puts $\lambda=(X,Y)$ in a rectangular lattice,
a contradiction.

Thus $S$ is infinite and lies on the second axis almost surely
by Lemma~\ref{matrixgeometry}. Every row has at least two letters
by Lemma~\ref{smalldet}. We have $U_s\subseteq\mathcal R$ for all
$s$ almost surely. If more than $R_0$ inclusions were proper with
positive probability, fix $R_0+1$ such sites and their subspaces
on an event of positive probability. The finite witnesses and
Lemma~\ref{rowexceptions} would give positive lower limiting mass
in finitely many rectangular lattices, again impossible.
Hence for some $n_0$ we have $U_s=\mathcal R$ for all $s>n_0$
on an event of positive probability. Lemma~\ref{rowtail} gives
$b\in\Z$, a contradiction.
\end{proof}

\section{Mixed rational eigenvalues}\label{sec:mixed}

Write $A=\operatorname{diag}(a,b)$, where $|a|=P/B$ in lowest
terms, $P>B>1$, and $b$ is an integer with $|b|>1$.
Suppose that $D-D$ spans the plane and two digits differ by
$(t,0)$, $t\ne0$. We call them a horizontal pair. We shall
derive a contradiction by estimating the mass at large first
frequencies, initially on a rectangular lattice and then without
any restriction on the second frequency.

\subsection{Estimates on arithmetic progressions}

Write $\lambda=(X_\lambda,Y_\lambda)$ and let $H_j$ be the
centered, normalized first-coordinate test at $j$. Fix an even
integer $d\ge2$ and consider only the sites $ds$, $s\ge1$.
Write
\[
 \alpha=a^d=p/u,\quad p=P^d,\quad u=B^d,\quad \beta=b^d .
\]
Take $\kappa\log\alpha>2$ and $\sigma>0$ so small that
\[
       \sigma(1+\kappa\log\max(p,\beta u))<\log u .
\]
On a shell
\begin{equation}\label{outerxshell}
  e^{\sigma n/2}\le|\alpha^{-n}X|\le e^{\sigma n}
\end{equation}
use the indices
\[
 I_n=\{n+1,\ldots,n+\lceil\kappa\sigma n\rceil\},
 \qquad J=\{s\in I_n:ds\ne j\}.
\]
All other sites can be included in an auxiliary Hilbert space.

For fixed positive integers $D_0$ and $Q$, every residue class
modulo $D_0$ contains at least $c\log n-C$ indices $s\in J$ with
\begin{equation}\label{mixedprogression}
        \operatorname{dist}(Q\alpha^{-s}Xt,\Z)\ge\delta
\end{equation}
for some $\delta>0$ independent of $n,X,j$. Indeed, along this
progression the good-run argument preceding \eqref{decay} applies
with expansion $\alpha^{D_0}$. The absolute values start above
$c'e^{\sigma n/2}$ and end below $C'e^{-\sigma n}$, and at most
one site is omitted. At any such index, the local vectors for
fixed $X$ lie in the hyperplane prescribing the entry ratio
$\ee(\alpha^{-s}Xt)$ on the pair. The squared norm of the
projection of $1$ onto this hyperplane is
\begin{equation}\label{mixedhyperplane}
       1-\frac{|1-\ee(\alpha^{-s}Xt)|^2}{2m}\le1-\varepsilon_0
\end{equation}
for some $\varepsilon_0>0$, since $\operatorname{dist}(\alpha^{-s}Xt,\Z)\ge\delta/Q$. Losses at
distinct sites multiply for every vector in the tensor product
of the indicated subspaces.

As in the proof of Lemma~\ref{matrixlatticezero}, take
$n_i=\lfloor(1+\delta')^i\rfloor$ with $\delta'>0$ and
$\delta'(\log\alpha+\sigma/2)<\sigma/2$. Then
\[
 (\alpha e^\sigma)^{n_{i-1}}<|X|\le(\alpha e^\sigma)^{n_i}
 \quad\Longrightarrow\quad \eqref{outerxshell}\ \text{at }n=n_i
\]
for large $i$. Thus a squared coefficient bound $Cn^{-\eta}$
on each shell, uniform in $j$, yields the bound
$C'(\log(2+R))^{-\eta}$ on $|X|\ge R$ by geometric summation.

\subsection{The rectangular lattice estimate}

\begin{lemma}\label{rectangular8}
For every translate $\mathcal L$ of $\tau\Z\times\tau'\Z$ with
$\tau\tau'\ne0$ there exist $C,\eta>0$ such that for $R\ge1$,
uniformly in $j$,
\[
 \sum_{\lambda\in\Lambda\cap\mathcal L,\ |X_\lambda|\ge R}
        |\ip{H_j}{x_\lambda}|^2 \le C(\log(2+R))^{-\eta}.
\]
The estimate holds for any translated spectrum. In fact it only
requires the products indexed by $\Lambda\cap\mathcal L$ to be
orthonormal in the uniform digit space.
\end{lemma}
\begin{proof}
We prove the shell bound just described. The second frequencies
will be grouped by congruence modulo $\beta^n$. Across groups
we use \eqref{gramadd}. Within a group each local zero can occur
only where two integers first differ modulo successive powers
of $\beta$. This determines which inner products to retain.

By Lemma~\ref{coloring}, partition the family into finitely many
colors so that at each local zero within a color the digits split
into cancelling groups with all phase ratios in each group
$q$th roots of unity, for a fixed $q$. Indeed, over $\Z[1/(P|b|)]$
use the frequency module generated by $(\tau,0),(0,\tau')$ and
the argument module generated by $\tau w_1,\tau'w_2$, $w\in D-D$.
Multiplying $\tau'$ by a fixed positive integer and partitioning
into finitely many more cosets, we may assume that
$\tau' w_2\in\Q$ implies $\tau'w_2\in\Z$ for $w\in D-D$.
Write the frequencies in one family as
\[
             X_i=X_*+\tau l_i,\qquad Y_i=Y_*+\tau' k_i,
             \qquad l_i,k_i\in\Z .
\]

\smallskip\noindent\emph{The possible zeros.}
On the rational span of $1$ and the $\tau w_1,\tau'w_2$ choose a
$\Q$-linear map $\pi$ to $\Q$ fixing $1$ and preserving nonvanishing
on this finite list. This amounts to avoiding finitely many proper
affine hyperplanes. Put
$(U_w,V_w)=C(\pi(\tau w_1),\pi(\tau'w_2))\in\Z^2$ for a common
denominator $C$. At a local zero at $ds$, any two letters in the
same cancelling group satisfy, for $l=l_i-l_{i'}$, $k=k_i-k_{i'}$,
\begin{equation}\label{mixedinteger}
 q(\alpha^{-s}lU_w+\beta^{-s}kV_w)\in\Z .
\end{equation}
Indeed, apply $C\pi$ to the actual integral relation. Unequal
phases give a nonzero integer.

Take $d$ even and large. Since $|a|\ne|b|$, we can ensure that
the finitely many mixed directions $(U_w,V_w)$, $U_w V_w\ne0$,
after scaling by $\operatorname{diag}(\alpha^{-s},\beta^{-s})$,
never coincide at distinct indices $s$. Also require that for every
$V_w\ne0$ the part of $qV_w$ supported on primes dividing $b$ divides
$\beta=b^d$. Then
\begin{equation}\label{vel}
        \beta^s\mid qk V_w,\quad V_w\ne0
                        \quad\Longrightarrow\quad \beta^{s-1}\mid k .
\end{equation}
Now fix $\kappa,\sigma$ as above. In what follows $s\in J$ and $n$
is large. In particular $|l|\le C'\alpha^n e^{\sigma n}$.
Partition the indices $i$ by $k_i\bmod\beta^n$.
For each primitive integer direction $(U,V)$ of a mixed vector
$(U_w,V_w)$, $UV\ne0$, using one choice of sign, assign the label
\[
        f_{s,U,V}(i)=Q(\alpha^{-s}l_i U+\beta^{-s}k_i V)\bmod 1 ,
\]
where $Q$ is divisible by every nonzero $qV_w$ and by $qc$
whenever $(U_w,V_w)=c(U,V)$ with $c\in\Z\setminus\{0\}$.
Thus a mixed relation \eqref{mixedinteger} gives an agreeing label.

Within one class, \eqref{mixedinteger} implies $lU_w=0$.
Indeed $\beta^n\mid k$, so
$p^s\mid q\beta^{s-n}lU_w$ by coprimality of $p,u$.
The latter integer has size at most
$C'\beta^{\lceil\kappa\sigma n\rceil}\alpha^ne^{\sigma n}=o(p^n)$.
Likewise an agreeing label within a class requires $l=0$,
and $V_w=0$ forces $lU_w=0$ even across classes.

Across classes, \eqref{vel} excludes a nonzero relation with
$lU_w=0$, since $s>n$. Thus a zero forces a mixed label to agree
and $l\ne0$. Two agreeing labels at $s,s+h$, $h\ge0$, with
directions $(U,V),(U',V')$, give on eliminating $k$
\[
      p^s\mid Ql\big(p^h V'U-(\beta u)^h VU'\big).
\]
Here we multiplied the second relation by $\beta^h V$ and
the first by $V'$ before subtraction, using only $\gcd(p,u)=1$.
The integer on the right has size
$O(\alpha^n e^{\sigma n}\max(p,\beta u)^{\lceil\kappa\sigma n\rceil})
=o(p^n)$. Parallelism thus follows, forcing $h=0$ and the
same direction, for which we use a single representative.

\smallskip\noindent\emph{Across classes.}
Use \eqref{gramadd} on a finite subfamily in this shell,
with $x_{is}=x_{ds}(\lambda_i)$ and all other factors in $v_i$.
The preceding uniqueness makes $H$ block diagonal by classes.
Within one class its added terms are block diagonal by exact $X$.
For fixed $X$ their sum has norm $O(n^{-\eta})$ as follows.

Fix one mixed direction and one parity of $s$. At sites of that
parity replace $x_{is}$ by
\[
          p_{is}1\ \oplus\ e_{f_{s,U,V}(i)}
                      \otimes(x_{is}-p_{is}1),
\]
where the $e_f$ are orthonormal and the constant line is common.
The products remain orthonormal. Indeed, for equal $X$ a local
zero requires $\beta^s\mid q k V_w$ for some $V_w\ne0$, so the
labels agree since $q V_w\mid Q$. The added terms for this list
are precisely the Gram matrices of the components nonconstant only
at the indicated site in $J$. These components are mutually
orthogonal across sites, and all are constant on the opposite
parity. Projection onto constants there has squared norm
$O(n^{-\eta})$ on the span of the new family by
\eqref{mixedprogression} with $D_0=2$, $Q=1$ and
\eqref{mixedhyperplane}, since those factors were untouched.
Sum over the finitely many directions and parities.

It remains to bound $G(\varnothing)$ within a single class.
For such a pair any local zero at $ds$ satisfies
\begin{equation}\label{firstsplit}
        \beta^{s-1}\mid k_i-k_{i'},\qquad
        \beta^s\nmid k_i-k_{i'} .
\end{equation}
In fact $lU_w=0$ for every within-group difference, so the
horizontal phase difference is zero. Two unequal phases imply
$k\ne0$ and give the first divisibility by \eqref{vel}. The actual
phase ratios give $q\beta^{-s}k\tau'w_2\in\Z$ throughout each
cancelling group. Thus $\tau'w_2$ is rational and hence integral
by our initial refinement. If $\beta^s\mid k$, all the ratios
would equal one, a contradiction.

\smallskip\noindent\emph{A projection preserving the means.}
Group digits into rows $R$ by first coordinate and second coordinate
modulo $(\tau')^{-1}\Q$. If $X_i\ne X_{i'}$, the preceding argument
places each cancelling group in a single row at a local zero.
Thus the spaces
\[
                E_{is}=\Span\{\one_R x_{is}:R\text{ a row}\}
\]
are orthogonal for the two indices there. Let $x'_{is}$ be the
projection of $x_{is}$ onto $\Span\{P_{E_{is}}1\}$. Since $x_{is}$
belongs to $E_{is}$, this preserves $p_{is}$, even if $P_{E_{is}}1=0$.
It preserves all the indicated zeros for distinct $X$, even under
one-sided replacement. For equal $X$ a zero may be lost.

There exist integers $Q_1,L\ge1$ such that if
$[s,s+L-1]\subseteq J$ and \eqref{mixedprogression} holds for
$Q=Q_1$, $X=X_i$, then some index $r$ in this window satisfies
$\|x'_{ir}\|^2\le1-\varepsilon$, with $\varepsilon>0$ depending
on $\delta$ but independent of the frequencies.
To prove this, write each row as
$\{(x_R,c_R+k/\tau'): k\in E_R\}$ with $E_R\subseteq\Z$,
choosing $c_0=c_1$ on the rows containing the horizontal pair
and $x_1-x_0=t$. Put
\[
  M_R(w)=|E_R|^{-1}\sum_{k\in E_R}w^k,\qquad
  w_r=\ee(\beta^{-r}Y_i/\tau'),\qquad z_r=\ee(\alpha^{-r}X_i t).
\]
The row means are $\zeta_{R,r}M_R(w_r)$, with unimodular
$\zeta_{R,r}$ satisfying $\zeta_{1,r}=z_r\zeta_{0,r}$.
The squared norm of $x'_{ir}$ is the squared modulus of the
weighted average of these means divided by the weighted average
of their squared moduli, with weights $|E_R|/m$ and value zero
if the denominator vanishes.

To choose $L$ and $Q_1$, consider a window of arbitrary fixed
length on which all the norms tend to one along a sequence.
Pass to a limit of all phases. First divide the Laurent polynomials
$M_R$ by their greatest common divisor to obtain $H_R$ with no
common zero on the circle. Along this sequence the original
denominator is eventually positive. The division preserves the
quotient and keeps the new denominator positive in the limit.
Equality in Cauchy--Schwarz forces all $\zeta_{R,r}H_R(w_r)$
equal and nonzero, so $z_r=F(w_r)$ with $F=H_0/H_1$.
As $w_r=w_{r+1}^{\beta}$ and $z_r^u=z_{r+1}^p$, two consecutive
equalities put the first $z_r$ in a fixed finite set $F_*$.
Indeed if $F$ is nonconstant then
$F(w^\beta)^u=F(w)^p$ has finitely many solutions by the distinct
degrees $\beta u\deg F$ and $p\deg F$. The constant case is immediate.
Enlarge $F_*$ to contain $1$ and take $L=|F_*|+2$.
In any such limiting window two of the first $L-1$ values coincide, so their
common value has order dividing $p^h-u^h$ for some $1\le h<L$.
The transition then gives $z_s^{Q_1}=1$ for a fixed common
multiple $Q_1$ of the integers $u^L(p^h-u^h)$, $1\le h<L$.
Apply \eqref{mixedprogression} with $Q_1$ and step $D_0=L$.
For the resulting $\delta>0$ the closed distance condition rules
out such a limit, proving the uniform loss for some $\varepsilon>0$.

\smallskip\noindent\emph{The first differing residue.}
Use disjoint windows $(k,k+L]$ for $k=0,L,\ldots,M-L$, where $M$
is the least multiple of $L$ at least $\max J$. For each $X$ select
$h=\lfloor c_0\log n\rfloor$ windows contained in $J$ whose starts
$k+1$ satisfy \eqref{mixedprogression} for $Q_1$. This is possible
by the progression estimate with $D_0=L$, since only boundedly many
windows meet the endpoints or the omitted site. Make the replacements
throughout the selected windows for each $X_i$.

Let $G_k$ be the Gram matrix of these modified products after
projecting onto constants at $s\in J$ with $s>k$. Thus
$G_0=G(\varnothing)$ and $G_{k+L}\ge G_k$. Write $\mathcal D_k$
for restriction to diagonal blocks modulo $\beta^k$ of $k_i$.
Since $\mathcal D_0$ is the identity,
\begin{equation}\label{splitgram}
 G_0\le G_0+\sum_k\mathcal D_k(G_{k+L}-G_k)
   =\mathcal D_M G_M+\sum_k(\mathcal D_k-\mathcal D_{k+L})G_{k+L}.
\end{equation}
The first term on the right is diagonal by \eqref{firstsplit}.
Its entries are at most $(1-\varepsilon)^h$. Each summand retains
exactly the pairs first separated in $(k,k+L]$. Unless their $v$
factors are orthogonal, the original zero must lie in this window
by \eqref{firstsplit}. Thus a nonzero entry requires the same $X$
and a window selected for that $X$.

Fix $X$ and its $r$th selected window. In each block modulo
$\beta^{k+L}$ restore the original factors after $k+L$, which
leaves the projected vectors unchanged. Before projection these
products are orthogonal by \eqref{firstsplit} and have squared norms
at most $(1-\varepsilon)^r$. The $h-r$ remaining window starts
impose common hyperplanes for this $X$. By \eqref{mixedhyperplane}
each such diagonal block of $G_{k+L}$ has norm at most
\[
 (1-\varepsilon)^r(1-\varepsilon_0)^{h-r}
 \le\theta^h,\qquad \theta=\max(1-\varepsilon,1-\varepsilon_0)<1 .
\]
Still at fixed $X$, a block modulo $\beta^k$ contains at most
$\beta^L$ such subfamilies. Apply
$\|\sum_a y_a\|^2\le\beta^L\sum_a\|y_a\|^2$ to their synthesis
sums to bound the larger Gram matrix by $\beta^L\theta^h I$.
Subtracting $\mathcal D_{k+L}G_{k+L}\ge0$ preserves this upper
bound in the quadratic form sense, even though the difference need
not be positive. Only $h$ summands occur for
each $X$. Hence \eqref{splitgram} gives
$\|G_0\|\le(1+h\beta^L)\theta^h=O(n^{-\eta})$ for some $\eta>0$.

Together with the estimate across classes this bounds the original
Gram matrix of the constant projections on the whole shell.
Duality applies because $ds\ne j$ on $J$. Exhaustion by finite
subfamilies, summation over the finitely many initial families and
the geometric shell estimate prove the claim. The proof uses
only orthogonality of the products, which is preserved under
translation of the spectrum.
\end{proof}

\subsection{Fixed first frequencies}

Let $\mathcal R$ now be the space of functions constant on the
rows of equal second digit coordinate and set
\[
   W_{X,s}=\ee(a^{-s}X d_1)\mathcal R,\qquad
   \mathcal K_X=\overline{\Span}\{x_\gamma:\gamma\in\Lambda,\
                                           X_\gamma=X\}.
\]
Here $s$ denotes an original site and the exponential acts by
multiplication. In particular $\mathcal K_X$ lies in $W_{X,s}$
at each site. Write $P_j^+$ for the basis projection onto
$|X_\lambda|\ge |a|^{j/2}$ and $M_{h,j}$ for multiplication
by $H_j=h(\omega_j)$.

For every $f\in\mathcal H$,
\begin{equation}\label{mixedmass}
       \liminf_j\|P_j^+M_{h,j}f\|^2\ge c\|f\|^2
\end{equation}
with $c>0$ independent of $f$. Choose a real $g$ supported on
the pair with opposite values and $\ip{h}{g}=1$. For a cylinder
function $f$ and large $j$, a coefficient of $M_{g,j}f$ at a
frequency outside $P_j^+$ contains a factor bounded by
$C|a|^{-j}|X_\lambda|\le C|a|^{-j/2}$ by cancellation on the pair.
Lemma~\ref{tracelemma} therefore gives
$\|(I-P_j^+)M_{g,j}f\|\to0$. By independence,
$\ip{M_{h,j}f}{M_{g,j}f}\to\|f\|^2$. Both facts extend by density,
and Cauchy--Schwarz yields \eqref{mixedmass}.

For $\gamma\in\Lambda$ apply the moving test to $\Lambda-\gamma$
with probabilities $|\ip{M_{h,j}x_\gamma}{x_\lambda}|^2$.
Record also the indicator of $|X_\lambda|\ge|a|^{j/2}$ and denote
its limit by $L$. Use $S,U_s$ in the original coordinates,
translating the anchors back and multiplying the fixed-site spaces
by $x_s(\gamma)$. In every subsequential limit, almost surely on
$\{L=1\}$,
\begin{equation}\label{mixedlimits}
 \begin{gathered}
   S\subseteq\{\eta:X_\eta=X_\gamma\},\qquad
   U_s\subseteq W_{X_\gamma,s}\quad(s\ge1),\\
   \#\{s:U_s\ne W_{X_\gamma,s}\}\le R_0 ,
 \end{gathered}
\end{equation}
where $R_0$ is from Lemma~\ref{rowexceptions}.
Indeed, a finite $S$ on a subevent of positive probability would
force constant factors in the translated coordinates at $s=1,2$
by Lemma~\ref{movingspaces} and finite witnesses. Writing
$(X,Y)=\lambda-\gamma$, we would have
$a^{-s}Xw_1+b^{-s}Yw_2\in\Z$ for $w\in D-D$, $s=1,2$.
Rational inversion puts $Xw_1,Yw_2$ in a fixed cyclic subgroup
of $\Q$, hence $(X,Y)$ in a rectangular lattice by full span.
This contradicts Lemma~\ref{rectangular8} since the translated
cutoff still tends to infinity. Thus $S$ is infinite on this
event, and Lemmas~\ref{matrixgeometry} and~\ref{movingspaces}
give the two inclusions. If more than $R_0$ sites had proper
inclusion on a subevent of positive probability, countability
would allow us to fix those sites and their witnessing lists.
Lemma~\ref{rowexceptions} would again put the translated frequencies
in finitely many rectangular lattices, proving \eqref{mixedlimits}.

For $\gamma=0$, the first fixed site in \eqref{mixedlimits} and
finite witnesses give, up to mass tending to zero on the high
frequencies, $a^{-1}X_\lambda w_1\in\Z$ for all within-row
differences $w$. By \eqref{mixedmass} with $f=1$, such a nonzero
$X_\lambda$ exists, so the within-row differences are commensurate
and
\begin{equation}\label{Xlattice8}
 \liminf_j \sum_{\substack{|X_\lambda|\ge |a|^{j/2}\\
                       X_\lambda\in(a/t)\Z}}
            |\ip{H_j}{x_\lambda}|^2>0 .
\end{equation}

For a finite set $T$ of original sites let $\mathcal L_X(T)$
be the orthogonal complement of the span of all $Q^*x_\eta$
with $X_\eta\ne X$, where $Q$ ranges over the identity and
products of maps $K\to W_{X,s}$ on sites $s\in T$, acting as
the identity elsewhere. By completeness
$\mathcal L_X(T)\subseteq\mathcal K_X$. Since the allowed products
are closed under composition, $\mathcal L_X(T)$ is invariant
under all of them.

\begin{lemma}\label{mixedprojections}
For any $R_0+1$ pairwise disjoint finite sets $T_r$ of sites,
\[
      \|f\|^2\le C\sum_{r=0}^{R_0}
                \|P_{\mathcal L_X(T_r)}f\|^2
               \qquad (f\in\mathcal K_X)
\]
with $C$ independent of $X$ and the sets.
\end{lemma}
\begin{proof}
Take a finite sum $f$ of basis vectors with first frequency $X$.
For each $r$ approximate the projection of $f$ onto
$\mathcal L_X(T_r)^\perp$ within $\epsilon$ by a finite linear
combination $f_r$ of the defining vectors $Q^*x_\eta$.
Let $\mathcal A$ be the finite set of all anchors used.

Up to $o(1)$ of the squared coefficient mass of $P_j^+M_{h,j}f$,
a frequency $\xi$ has no zero at $j$ against any $\eta\in\mathcal A$,
and at most $R_0$ sites $s\in\bigcup_r T_r$ admit an
$\eta\in\mathcal A$ with
\[
          x_s(\xi)\perp x_s(\eta),\qquad
          x_s(\eta)\not\perp W_{X,s}.
\]
Indeed these are finite indicator conditions. For each summand
of $f$ they follow in every subsequential limit from
\eqref{mixedlimits}, since any such site has $U_s\ne W_{X,s}$.
Cauchy--Schwarz transfers the assertion to the finite sum.

At least one $T_r$ avoids all these exceptional sites.
For large $j$, $\xi\notin\mathcal A$ by the cutoff and
$j\notin\bigcup_r T_r$. Thus for every anchor used in $f_r$
there is a zero away from $j$, and this zero persists under
the allowed maps on $T_r$ acting on $x_\xi$. It follows that
$\ip{M_{h,j}f_r}{x_\xi}=0$. Summing over the possible $r$ and
using Parseval, we obtain
\[
   \|P_j^+M_{h,j}f\|^2
   \le o(1)+\sum_r\|M_{h,j}(f-f_r)\|^2
   \le o(1)+\|h\|_\infty^2\sum_r
             (\|P_{\mathcal L_X(T_r)}f\|+\epsilon)^2 .
\]
Apply \eqref{mixedmass}, let $\epsilon\searrow0$ and use density.
The sets $T_r$ were held fixed while taking the limit. The resulting
bound depends only on the test and the constant in \eqref{mixedmass},
so it applies to every subsequent choice of these sets.
\end{proof}

\begin{proposition}\label{horizontal8}
For $A=\operatorname{diag}(a,b)$ with $a$ rational nonintegral
and $b$ integral, spectrality rules out a horizontal pair
whenever $D-D$ spans the plane.
\end{proposition}
\begin{proof}
Return to the shell parameters preceding \eqref{outerxshell},
now with $d=2$. Consider a shell with
$X\in(a/t)\Z$. For distinct $X,X'$ in the shell and every
$s\in J$, the spaces $W_{X,ds}$ and $W_{X',ds}$ are not orthogonal.
Indeed, on the row containing the pair, the sum
$\sum_{d'\in R}\ee(\alpha^{-s}(X-X')d'_1)$ is, up to a phase,
a nonzero Laurent polynomial in $\ee(\alpha^{-s}(X-X')t/D_1)$
for some fixed integer $D_1>0$ by commensurability.
Its root-of-unity zeros have bounded order. Writing
$X-X'=al/t$, $l\in\Z\setminus\{0\}$, a zero would imply
$P^{ds-1}\le C|l|$, impossible since
$|l|\le C'\alpha^n e^{\sigma n}=o(p^n)$ and $s>n$.

Partition $\{ds:s\in J\}$ into the $R_0+1$ sets $T_r$
according to $s$ modulo $R_0+1$. Fix one such $T$ and let $P_T$
denote projection onto constants on $T$. The spaces
$P_T\mathcal L_X(T)$ for distinct $X$ in the shell are mutually
orthogonal. To see this, replace the constant projection at each
site by a rank-one map with the same input functional and an
output vector in the corresponding $W$ space. Choose the two
outputs at each site to have nonzero inner product. The resulting
vectors are orthogonal by invariance and orthogonality of the
$\mathcal K_X$. Their inner product is the inner product of the
original contractions times the nonzero product of the output
inner products, proving the assertion.

By \eqref{mixedprogression} with $Q=1$ and \eqref{mixedhyperplane},
the squared norm of $P_T$ on each $\mathcal L_X(T)$ is at most
$Cn^{-\eta}$ for some $\eta>0$. Hence the same bound holds on
their orthogonal sum by the preceding paragraph. Since $P_TH_j=H_j$,
duality gives
\[
            \sum_X\|P_{\mathcal L_X(T)}H_j\|^2\le Cn^{-\eta}.
\]
Apply Lemma~\ref{mixedprojections} to $P_{\mathcal K_X}H_j$
and sum over $X$. The result is the same type of bound for
$\sum_X\|P_{\mathcal K_X}H_j\|^2$ on the shell, with no restriction
on the second frequency. Summing over shells contradicts
\eqref{Xlattice8}.
\end{proof}

\begin{theorem}\label{finalmixed}
For a spectral planar system with one rational nonintegral
eigenvalue and one integer eigenvalue, the projection onto the
integer coordinate in diagonal coordinates has commensurate digit
differences and distinguishes all distinct words of the same
length. In particular the OSC holds.
\end{theorem}
\begin{proof}
Use the coordinates of Proposition~\ref{horizontal8} and first
suppose $D-D$ spans the plane. A collision of projected words of
length $l$ gives a horizontal pair in the alphabet of $l$-blocks,
since exact overlaps are excluded.
The blocked system has full affine span and eigenvalues $a^l,b^l$
of the same two types. Proposition~\ref{horizontal8} rules this out.

Apply the centered first-coordinate test once more. If $S$ were
infinite with positive probability, the argument of
Lemma~\ref{matrixgeometry} would force the moving factor to sum
to zero on each row of equal second coordinate. These rows are
singletons. Hence $S$ is finite almost surely. By
\eqref{matrixagreement} the first two factors are constant with
probability tending to one along the subsequence. As in the derivation of
\eqref{mixedlimits}, $X_\lambda u_1,Y_\lambda u_2$ then have
bounded denominators for every $u\in D-D$. If the second-coordinate
differences are not commensurate, this forces $Y_\lambda=0$ and
puts $X_\lambda$ in a fixed cyclic group. The mass of this family
tends to zero by Lemma~\ref{matrixlatticezero}. Indeed, take $W$
to be the first frequency axis and use the generator of the cyclic
group as basis, so $T|_W$ has matrix $[a]$. This contradiction
proves commensurability. As $b$ is an integer, all nonzero projected word differences lie in a fixed
discrete group, giving \eqref{sep}.

For completeness, if $D-D$ spans an invariant line, the line
case of Lemma~\ref{scalaraux} forces that line to be the integer
axis, and the claim follows from absence of exact overlaps.
If the line is not invariant, apply the result just proved to
$(A^2,D+AD)$. Its projected differences include the original
ones, and padding both words to even length preserves any
projected collision.
\end{proof}

\begin{proof}[Proof of Theorem~\ref{fullplane}]
Subsection~\ref{sec:prelim-reduction} gives equal weights and
excludes exact overlaps. We collect the conclusions giving
\eqref{twostages}. In Propositions~\ref{planemain} and
\ref{integers}, the projection with commensurate differences,
after rescaling, is integer-valued on $\Delta$, and the
differences in its kernel lie in a cyclic group. In the case
of two independent integral evaluations, use one as $f$ and
restrict the other to $\ker f$.

In the cases left after those propositions, Theorem~\ref{matrixalmost}
gives either these two evaluations
or an integer coordinate distinguishing all words, except for
two rational eigenvalues of distinct moduli with at least one
noninteger. Theorem~\ref{bothbad} excludes two nonintegers,
and Theorem~\ref{finalmixed} gives the required integer
coordinate in the remaining case. If $\Delta\cap\ker f=\{0\}$,
any nonzero $v\in\ker f$ suffices.

These conclusions are preserved under linear conjugacy. They
also pass from any block system to the original system by
padding, since the set $\Delta$ is unchanged. On an invariant
line the one-dimensional conclusion of Lemma~\ref{scalaraux}
gives an integral evaluation after rescaling, which we extend
linearly to the plane. This proves \eqref{twostages}, hence
\eqref{sep} and the OSC.
\end{proof}

\section*{Use of AI}
The author used ChatGPT and Codex (OpenAI) to assist with the
development and checking of the proofs, English editing, and
LaTeX preparation. The author takes responsibility for the content.

\end{document}